\documentclass[11pt]{amsart}
\usepackage[margin=1.05in]{geometry}
\usepackage{amsmath,amssymb,amsthm,enumitem,booktabs,xcolor,microtype}
\usepackage[hypertexnames=false,colorlinks,linkcolor=blue!60!black,citecolor=green!40!black,urlcolor=blue!60!black]{hyperref}
\hypersetup{pdftitle={The large sieve with polynomial moduli over Fq[t]: a criterion for Zhao's conjecture},
 pdfauthor={Nilanjan Bag, Stephan Baier, Sagnik Chakraborty, Sean B. Lynch}}
\setlist[enumerate]{leftmargin=2.15em,topsep=4pt,itemsep=3pt}
\numberwithin{equation}{section}
\newtheorem{theorem}{Theorem}[section]
\newtheorem{proposition}[theorem]{Proposition}
\newtheorem{lemma}[theorem]{Lemma}
\newtheorem{corollary}[theorem]{Corollary}
\newtheorem{maintheorem}{Theorem}
\theoremstyle{definition}
\newtheorem{definition}[theorem]{Definition}
\theoremstyle{remark}
\newtheorem{remark}[theorem]{Remark}
\newtheorem{example}[theorem]{Example}
\newtheorem{examples}[theorem]{Examples}
\newcommand{\F}{\mathbb F}\newcommand{\Z}{\mathbb Z}
\newcommand{\eps}{\varepsilon}
\newcommand{\T}{\mathbb T}
\newcommand{\e}{\mathrm e}
\newcommand{\dl}{\partial}
\newcommand{\cX}{\mathcal X}\newcommand{\cY}{\mathcal Y}
\newcommand{\cB}{\mathcal B}
\newcommand{\bK}{\mathbf K}\newcommand{\bE}{\mathbf E}\newcommand{\bL}{\mathbf L}

\title[Polynomial moduli over $\F_q\lbrack t\rbrack$]{The large sieve with polynomial moduli over $\F_q[t]$:\\ a criterion for Zhao's conjecture}

\author{Nilanjan Bag}
\address{Nilanjan Bag, Thapar Institute of Engineering and Technology, Department of Mathematics, Patiala, Punjab-147001, India}
\email{nilanjanb2011@gmail.com}
\author{Stephan Baier}
\address{Stephan Baier, Ramakrishna Mission Vivekananda Educational and Research Institute, Department of Mathematics, G.~T.~Road, PO Belur Math, Howrah, West Bengal 711202, India}
\email{stephanbaier2017@gmail.com, stephan@gm.rkmvu.ac.in}
\author{Sagnik Chakraborty}
\address{Sagnik Chakraborty, Ramakrishna Mission Vivekananda Educational and Research Institute, Department of Mathematics, G.~T.~Road, PO Belur Math, Howrah, West Bengal 711202, India}
\email{jusagnik28@gmail.com}
\author{Sean B. Lynch}
\address{Sean B. Lynch, Westlake University, No.~600 Dunyu Road, Sandun Town, Xihu District, Hangzhou, Zhejiang Province 310030, China}
\email{sblynch@westlake.edu.cn}

\date{17 December 2026}

\begin{document}
\begin{abstract}
Let $F\in\F_q[t][X]$ have degree $k\ge2$ in $X$, and let $n$ run
over monic polynomials of norm at most $Q$. We prove that the large
sieve constant for the moduli $F(n)$ and sums of length $N$ is
$\ll_{\eps,F,q}Q^\eps(Q^{k+1}+N)$ for every $\eps>0$ if and only if
$p\nmid k$ and $F'\mid F$ in $\F_q(t)[X]$, where $p$ is the
characteristic. In particular, the analogue of Zhao's conjecture for
$n^k$ holds exactly when $p\nmid k$.

The upper bound uses an auxiliary function built from Hasse derivatives
with respect to $t$. When the criterion fails, clusters of reduced
fractions force a loss of at least a constant times $Q^{1/3}$ at the
critical scale. For powers prime to $p$ we also give an explicit
bound uniform in $q$ by B\'ezout's inequality. We determine the
large sieve constant up to a factor $Q^{o(1)}$ for all powers in
every characteristic and for quadratics in odd characteristic.
For $n^{p^e}+C$ we obtain matching bounds up to constant factors.
\end{abstract}

\maketitle
\tableofcontents

\section{Introduction}\label{sec:intro}

Zhao's conjecture \cite{Zh} predicts that the large sieve for the moduli
$n^k$, $n\le Q$, over the integers has constant
$\ll_\eps Q^\eps(Q^{k+1}+N)$ for sums of length $N$.
The two terms reflect the number of reduced fractions and the number
of summands. We determine exactly which polynomial moduli satisfy this
bound over $\F_q[t]$. The answer for powers depends only on whether
the characteristic divides $k$. For general polynomials it also depends
on the multiplicities of the factors of the derivative.

\subsection{The large sieve constant}
Let $q$ be a power of the prime $p$, and put
\[
 A=\F_q[t],\qquad K=\F_q(t),\qquad K_\infty=\F_q((1/t)),\qquad
 \T=\{x\in K_\infty:|x|<1\},
\]
where $|x|=q^{\deg x}$ and $|0|=0$. Write $V_m=\{a\in A:\deg a<m\}$.
Fix $F\in A[X]$ of degree $k\ge2$ with leading coefficient $c_k$.
For integers $Q_0,N_0\ge1$ put $Q=q^{Q_0}$ and $N=q^{N_0}$.
Let $\mathcal X_F(Q_0)$ be the multiset of fractions
\[
 \frac a{F(n)},\qquad n\in A\ \text{monic},\quad
 \deg n\le Q_0,\quad F(n)\ne0,\quad
 a\in V_{\deg F(n)},\quad \gcd(a,F(n))=1 .
\]
We count each pair $(n,a)$ once, even when different parameters give
the same fraction. Write $D_F=D_F(Q_0,N_0)$ for the least constant
such that
\begin{equation}\label{eq:LSFF}
 \sum_{x\in\mathcal X_F(Q_0)}
 \left|\sum_{\nu\in V_{N_0}}z_\nu\,\e(\nu x)\right|^2
 \le D_F\sum_{\nu\in V_{N_0}}|z_\nu|^2
\end{equation}
for all complex $z_\nu$, with the character $\e$ of
Section~\ref{sec:duality}. We use $Q^{o(1)}$ for a positive factor
between $Q^{-\eps}$ and $Q^\eps$ for every $\eps>0$ and all sufficiently
large $Q$, with $q,F$ fixed and uniformly in $N_0$.

Orthogonality gives the exact identity
\begin{equation}\label{eq:countintro}
 D_F=N\max_{\alpha\in\T}
 \#\{x\in\mathcal X_F(Q_0):|x-\alpha|<1/N\}.
\end{equation}
For monic $n$ of sufficiently large degree $\kappa$, put
$\rho_\kappa=\deg F(n)=k\kappa+\deg c_k$. Before imposing coprimality,
there are $q^{\rho_\kappa+\kappa}$ pairs of this degree. At the
\emph{critical scale} $N_0=\rho_\kappa+\kappa$ there are exactly this
many balls. Write $M_F(\kappa)$ for the largest number of reduced pairs
of degree $\kappa$ in a single such ball. The same definition applies
at smaller $\kappa$ whenever the degree formula holds.

\subsection{The criterion}\label{sec:results}
Call $F$ \emph{exceptional} if $p\nmid k$ and $F'\mid F$ in $K[X]$,
where the derivative is with respect to $X$. Equivalently,
\begin{equation}\label{eq:formintro}
 F=(X-\xi)^rF_0(X^p),\qquad
 \xi\in K,\quad F_0\in K[X],\quad 1\le r<p
\end{equation}
by Lemma~\ref{lem:excform}.

\begin{maintheorem}[Criterion]\label{main:criterion}
Let $F\in A[X]$ be a polynomial of degree $k\ge2$. The following conditions are equivalent.
\begin{enumerate}[label=\textup{(\roman*)}]
\item $M_F(\kappa)=q^{o(\kappa)}$ as $\kappa\to\infty$.
\item For every $\eps>0$ and all $Q_0,N_0\ge1$,
\[
D_F(Q_0,N_0)\ll_{\eps,F,q}Q^\eps\bigl(Q^{k+1}+N\bigr).
\]
\item $F$ is exceptional.
\end{enumerate}
\end{maintheorem}

In particular, the bound
\begin{equation}\label{eq:Zhao}
 D_{X^k}\ll_{\eps,k,q}Q^\eps(Q^{k+1}+N)
\end{equation}
holds for every $\eps>0$ exactly when $p\nmid k$. For $p>k$ the
exceptional polynomials are precisely the $c(X-\xi)^k$. Small characteristic
allows further examples such as $X(X-1)^p$.

A simple example explains how a polynomial can fail the criterion.
For $F=X^2+1$, choose $b$ monic of degree $\lfloor\kappa/2\rfloor+1$
and take $n=bw$ monic of degree $\kappa$. Then
\begin{equation}\label{eq:clusterFF}
 \frac{w^2}{n^2+1}=\frac1{b^2}-\frac1{b^2(n^2+1)} .
\end{equation}
All these fractions are reduced and lie in one critical ball. For
$F=X^2$, however, the numerator and denominator of $w^2/n^2$ share
the factor $w^2$. In odd characteristic Theorem~\ref{main:criterion}
separates these two quadratics.

\subsection{Lower bounds}\label{sec:lowerintro}
Two invariants quantify such constructions. Define $F^{[j]}$ by
$F(X+Y)=\sum_jF^{[j]}(X)Y^j$. A nonconstant $G\in K[X]$ is
\emph{flat of order $\ell$} for $F$ if
\[
 (G,F)=1,\qquad G^{\ell-j}\mid F^{[j]}\quad(1\le j<\ell).
\]
Let $\ell(F)$ be the largest such order. For $p>k$ it is the largest
ramification index over a nonzero value. Also put
\[
 d_*(F)=\min_{\substack{h\in K\\ F(h)\ne0}}
              \deg_X\bigl(F-c_k(X-h)^k\bigr).
\]

\begin{maintheorem}[Cluster sizes]\label{main:size}
Let $F\in A[X]$ have degree $k\ge2$. There are constants $c>0$ and $C$, depending on $F$ and $q$, with the following properties.
\begin{enumerate}[label=\textup{(\alph*)}]
\item Suppose $p\nmid k$ and $F'\nmid F$. Put $\beta_p=\max\bigl(\frac13,\frac{p-1}{2p}\bigr)$. Then $M_F(\kappa)\ge q^{\beta_p\kappa-C}$ for $\kappa\ge C$, and for $Q_0\ge C$ and $N_0\ge1$
\[
D_F(Q_0,N_0)\ \ge\ c\,\Bigl(Q^{k+1}+N+Q^{1+k(1-\beta_p)}N^{\beta_p}\Bigr).
\]
\item In every characteristic, with $\ell=\ell(F)$ and $d_*=d_*(F)$, for $Q_0\ge C$ and $N_0\ge1$
\[
D_F(Q_0,N_0)\ \ge\ c\,\Bigl(Q^{k+1}+N+Q^{1+k/\ell}N^{1-1/\ell}+Q^{2-d_*/k}N^{1-1/k}\Bigr),
\]
and $M_F(\kappa)\ge q^{(1-1/\ell)\kappa-C}$ for $\kappa\ge C$ if $\ell\ge2$.
\item Let $p\mid k$, and let $u$ be the largest power of $p$ which divides $k$. Then $M_F(\kappa)\ge q^{\lceil(1-1/u)\kappa\rceil}$ for $\kappa\ge C$.
\end{enumerate}
In particular, if $F$ is nonexceptional, then $M_F(\kappa)\ge q^{\kappa/3-C}$ for $\kappa\ge C$.
\end{maintheorem}

Section~\ref{sec:lower} gives the constructions. Ramification
over a nonzero value gives the term involving $\ell(F)$, and a shift
as in the definition of $d_*(F)$ can improve it
(Example~\ref{ex:leading}). In small characteristic a factor of $F$
may have higher multiplicity in $F'$ than in $F$. A congruence with
a nonunit right-hand side then gives clusters even when $\ell(F)=1$.
Finally, if $p\mid k$, Frobenius makes the reciprocals $1/F(n)$ cluster
at infinity.

\subsection{Explicit upper bounds and special cases}
\begin{maintheorem}[B\'ezout's bound]\label{main:bezout}
Let $k\ge2$ be prime to $p$. For all $Q_0,N_0\ge1$,
\[
D_{X^k}(Q_0,N_0)<\frac k{k-1}\,Q^{\log_q k}\bigl(Q^{k+1}+N\bigr).
\]
More generally, if $F\in A[X]$ is exceptional of degree $k$, then
\[
D_F(Q_0,N_0)\ll_{F,q}Q^{\log_q k}\bigl(Q^{k+1}+N\bigr).
\]
\end{maintheorem}

For $p\nmid k$ this gives \eqref{eq:Zhao} with an absolute constant
when $q\ge k^{1/\eps}$. At the critical scale the bound
$M_{X^k}(\kappa)\le k^\kappa$ is sharp if $k\mid q-1$ and
$\kappa\le q$. For fixed $q$ and $k\mid q-1$ the lower bound in
Proposition~\ref{prop:rate} gives $\log M_{X^k}(\kappa)\gg_{q,k}
\kappa/\log\kappa$. Thus the $o(\kappa)$ in Theorem~\ref{main:criterion}
cannot in general be replaced by $O(\kappa^{1-\delta})$ for any $\delta>0$.

\begin{maintheorem}[Quadratic moduli]\label{main:quad}
Let $p$ be odd, and let $F\in A[X]$ be a polynomial of degree $2$. For every $\eps>0$,
\[
D_F(Q_0,N_0)\ll_{F,q,\eps}Q^\eps\bigl(Q^3+N+Q^2\sqrt N\bigr).
\]
If $F$ has nonzero discriminant, then $\ell(F)=2$, and
\[
D_F(Q_0,N_0)=Q^{o(1)}\bigl(Q^3+N+Q^2\sqrt N\bigr).
\]
\end{maintheorem}

For $F=X^u+C$, $u=p^e>1$ and $C\in A$, we obtain
\[
 D_{X^u+C}\asymp_{F,q}Q^{u+1}+N+Q^2 N^{1-1/u}
\]
for sufficiently large $Q_0$, with exact local maxima in
Proposition~\ref{prop:frobexact}. For $k=uv$ with $p\nmid v$,
Corollary~\ref{cor:mixedfixed} gives
\begin{equation}\label{eq:mixedintro}
 D_{X^k}=Q^{o(1)}\bigl(Q^{k+1}+N+Q^{v+1}N^{1-1/u}\bigr).
\end{equation}

\subsection{Methods and earlier work}\label{sec:outline}
For unrestricted moduli over $A$ the large sieve is due to Hsu
\cite{Hs}. Baier and Singh studied powers in \cite{BS,BSe} and
squares in \cite{BSsq}, with related results in \cite{BS20}.
Section~\ref{sec:lit} determines when their proposed bound
with base $q+1$ holds. For squares over the integers the estimate
of Baier and Zhao \cite{BZ} loses $Q^{1/2}$ at $N=Q^3$.
The companion paper \cite{BCLZ} reduces this loss to $Q^{2/5+\eps}$
and constructs clusters for polynomial moduli with more than one
root. A revision in preparation gives $Q^{3/8+\eps}$.
The constructions in Section~\ref{sec:lower} and the quadratic
argument in Section~\ref{sec:quadFF} develop the corresponding methods
over $A$.

Our results are independent of the manuscript~\cite{RLS} deriving
Zhao's conjecture over the integers from Vojta's conjecture, and we
learnt of it only after preparing a draft containing proofs of all four
main theorems, including the function field analogue of Zhao's
conjecture for $p\nmid k$.

Our upper bounds use two kinds of differentiation. In
Section~\ref{sec:bezout} the condition on a ball gives equations in
the coefficients of $n$, as in the earlier work on squares \cite{BBC}.
For $F=X^k$ with $p\nmid k$, the Jacobian at the critical scale is
invertible exactly at the solutions giving reduced fractions.
B\'ezout's inequality then counts those isolated points even if other
components have positive dimension.

For fixed $q$, Section~\ref{sec:fixedq} differentiates the fractions
with respect to $t$. The factorisation \eqref{eq:formintro} permits
two expressions for the same auxiliary function, each controlling
its poles at a different set of primes. We compare the degree needed
to clear the poles with the number of Laurent coefficients common
to a cluster. This argument gives no effective rate.
Section~\ref{sec:powertransfer} uses the fixed-field result to pass
from $G$ to $G^{p^e}$, and Section~\ref{sec:conj} records numerical
examples and open questions.

\section{Preliminaries}\label{sec:prelim}

\subsection{Balls and divisors}\label{sec:ring}
For $x\in K_\infty$, let $\deg x$ be the largest exponent of $t$ occurring in $x$, with $\deg 0=-\infty$. Write $[x]$ for its polynomial part and $c_i(x)$ for the coefficient of $t^{-i}$. The absolute value $|x|=q^{\deg x}$ is ultrametric. In particular, any point of an open ball can serve as its centre. For $x,x'\in\T=\{x:|x|<1\}$,
\begin{equation}\label{eq:balls}
 |x-x'|<q^{-N_0}
 \iff c_i(x)=c_i(x')\quad(1\le i\le N_0).
\end{equation}
Thus the $N=q^{N_0}$ possible initial coefficient vectors partition $\T$ into open balls of radius $1/N$. More generally each such ball splits into $q^h$ balls of radius $q^{-N_0-h}$ for every integer $h\ge0$.

For $0\ne s\in A$, let $\varphi(s)=\#(A/sA)^\times$. Write $\omega(s)$ and $\tau(s)$ for the numbers of distinct prime factors and monic divisors of $s$, respectively. Primes are monic irreducibles.

\begin{lemma}\label{lem:div}
For every $\eps>0$ and monic $s\in A$,
$2^{\omega(s)}\le\tau(s)\ll_{\eps,q}|s|^\eps$.
\end{lemma}
\begin{proof}
Count squarefree divisors for the first inequality. In
$\tau(s)|s|^{-\eps}=\prod_{\pi^\nu\|s}(\nu+1)|\pi|^{-\nu\eps}$
each factor is at most one if $|\pi|^\eps\ge2$. For the finitely many remaining primes it is bounded independently of $\nu$.
\end{proof}

\subsection{Reduction to the critical scale}\label{sec:duality}
Take $\e(x)=\psi(c_1(x))$ for a non-trivial additive character $\psi$ of $\F_q$. For the multiset in \eqref{eq:LSFF}, write
\[
 P(\alpha)=\#\{x\in\cX_F(Q_0):|x-\alpha|<1/N\}
\]
and let $P_\kappa(\alpha)$ count just those pairs with $\deg n=\kappa$. When working at a single degree we always take $Q_0\ge\kappa$. Fractions in one such ball form a \emph{cluster}.

\begin{lemma}[Exact reduction to counting]\label{lem:dualFF}
$D_F(Q_0,N_0)=N\max_{\alpha\in K_\infty}P(\alpha)
=N\max_{\alpha\in\T}P(\alpha)$.
\end{lemma}
\begin{proof}
By definition, $D_F(Q_0,N_0)=\|U\|^2$ for the matrix
$U=(\e(\nu x))_{x\in\cX_F(Q_0),\,\nu\in V_{N_0}}$. By character orthogonality \cite[Ch.~5]{LN},
\begin{equation}\label{eq:orthFF}
 (UU^*)_{x,x'}=\sum_{\nu\in V_{N_0}}\e\bigl(\nu(x-x')\bigr)
 =N\,\mathbf 1_{\{|x-x'|<1/N\}} .
\end{equation}
Indeed, $c_1(\nu(x-x'))=\sum_{j=0}^{N_0-1}\nu_j c_{j+1}(x-x')$ is either zero for all $\nu=\sum_j\nu_jt^j$ or surjective onto $\F_q$, by \eqref{eq:balls}. Grouping the rows of $U$ by ball makes $UU^*$ block diagonal, with all entries in each diagonal block equal to $N$. Hence $\|U\|^2=\|UU^*\|$ is $N$ times the largest block size. For an empty family both sides vanish. Every occupied ball has a centre in $\T$.
\end{proof}

Write $F=\sum_{j=0}^k c_jX^j$ and $\kappa_0(F)=1+\max_j\deg c_j$. If $n$ is monic of degree $\kappa\ge\kappa_0(F)$, the term $c_kn^k$ determines the leading coefficient of $F(n)$ and
\begin{equation}\label{eq:rho}
 \deg F(n)=\rho_\kappa:=k\kappa+\deg c_k .
\end{equation}
Thus $M_F(\kappa)=\max_\alpha P_\kappa(\alpha)$ at $N_0=\rho_\kappa+\kappa$.

\begin{corollary}\label{cor:criticalFF}
Conditions \textup{(i)} and \textup{(ii)} of Theorem~\ref{main:criterion} are equivalent.
\end{corollary}
\begin{proof}
A ball of radius $q^{-N_0}$ lies in a critical ball or splits into smaller critical balls. Thus \eqref{eq:balls} gives
\[
 NP_\kappa(\alpha)\le M_F(\kappa)\max\{N,|c_k|q^{(k+1)\kappa}\}.
\]
The degrees below $\kappa_0(F)$ contribute $O_{F,q}(1)$ fractions in total. Under (i), $M_F(\kappa)\ll_{\eps,F,q}q^{\eps\kappa}$ for every $\eps>0$. Summing the geometric series over $\kappa\le Q_0$ and applying Lemma~\ref{lem:dualFF} gives (ii). Conversely, take $Q_0=\kappa$ and $N=|c_k|Q^{k+1}$ in (ii). Then, for $\kappa\ge\kappa_0(F)$,
$1\le M_F(\kappa)\le D_F(Q_0,N_0)/N\ll_{\eps,F,q}q^{\eps\kappa}$.
\end{proof}

\begin{lemma}[Elementary bounds]\label{lem:trivialFF}
For $\kappa\ge\kappa_0(F)$ and $\rho=\rho_\kappa$,
\[
 P_\kappa(\alpha)\le q^\kappa\max\{1,q^{\rho-N_0}\},
 \qquad P_\kappa(\alpha)\le k\quad\text{if }N_0>2\rho .
\]
Consequently $D_F(Q_0,N_0)\ll_{F,q} Q^{k+1}+NQ$, and
$D_F(Q_0,N_0)\ll_{F,q}N$ if $N_0>2\rho_{Q_0}$.
\end{lemma}
\begin{proof}
For fixed $n$ the numerators satisfy $|a-\alpha F(n)|<q^{\rho-N_0}$, so they lie in one coset of $V_{\max(0,\rho-N_0)}$. Summing over $n$ gives the first bound. Multiplying by $N$ and summing the resulting geometric series over degrees gives the first estimate for $D_F$.

Two distinct fractions with denominator degrees at most $R$ have distance at least $q^{-2R}$ by cross multiplication. Among parameters of degree at least $\kappa_0(F)$, equal reduced fractions have identical denominators since all have the same leading coefficient. For a fixed fraction there are at most $k$ parameters giving its denominator $s$, since $F(X)-s$ has degree $k$. Taking $R=\rho$ or $\rho_{Q_0}$ proves the remaining bounds by Lemma~\ref{lem:dualFF}, again allowing $O_{F,q}(1)$ fractions of small parameter degree.
\end{proof}

\subsection{Hasse derivatives}\label{sec:hasse}
Over any commutative ring the expansion
\begin{equation}\label{eq:hassedef}
 h(X+Y)=\sum_{j\ge0}h^{[j]}(X)Y^j
\end{equation}
defines the Hasse derivatives of a polynomial $h$. Thus $h^{[1]}=h'$ and $(X^k)^{[j]}=\binom kjX^{k-j}$ for $0\le j\le k$. Comparing coefficients of $Y^iZ^j$ in $h(X+Y+Z)$ gives
\begin{equation}\label{eq:hassecomp}
 (h^{[j]})^{[i]}=\binom{i+j}{j}h^{[i+j]}.
\end{equation}
For a non-constant polynomial over a field and $\xi$ in its algebraic closure, the \emph{ramification index} $e_h(\xi)$ is the multiplicity of $\xi$ in $h(X)-h(\xi)$ \cite[\S3.1]{MZ}. By \eqref{eq:hassedef} it equals $\min\{j\ge1:h^{[j]}(\xi)\ne0\}$. Thus $e_h(\xi)\ge2$ exactly at the \emph{critical points} $h'(\xi)=0$, whose images are the \emph{critical values}.

\subsection{Counting points by tangent spaces}\label{sec:AG}
Let $V=V(g_1,\ldots,g_r)\subseteq\mathbb A^m$ be the common zero set of polynomials over $\overline{\F}_q$. For each irreducible component $Z$, its degree is the number of points cut out on $Z$ by a general affine linear subspace of codimension $\dim Z$. A singleton component is an \emph{isolated point} and has degree one. We use four facts.
\begin{enumerate}[label=(G\arabic*)]
\item\label{G:dim} Each component $Z$ has $\dim Z\ge m-r$ \cite[Thm.~I.7.2]{Ha}.
\item\label{G:bezout} If all $g_i$ are non-constant, B\'ezout's inequality gives
$\sum_Z\deg Z\le\prod_{i=1}^r\deg g_i$
\cite[Thm.~1]{He}, \cite[Ex.~8.4.6]{Fu}. This bounds the number of isolated points even when other components have positive dimension.
\item\label{G:tangent} The tangent space of the system at $P\in V$ is the kernel of the Jacobian $(\partial g_i/\partial x_j)(P)$. Its dimension bounds $\dim Z$ from above for each $Z$ through $P$ \cite[Ch.~I, \S5]{Ha}. In particular, a trivial kernel implies isolation.
\item\label{G:affine} Each component satisfies $\#(Z\cap\F_q^m)\le(\deg Z)q^{\dim Z}$, even when $Z$ is defined only over an extension of $\F_q$ \cite[Prop.~2.3]{LR}. For the projective case see \cite[Cor.~3.3]{Cou}.
\end{enumerate}
For example, $xy=x(x-1)=0$ cuts out the line $x=0$ and the isolated point $(1,0)$. The Jacobian is invertible at $(1,0)$ and has rank one along the line.

\section{Constructing clusters}\label{sec:lower}

We first build clusters by making $F$ nearly constant on a residue class.
When $p\mid k$, the leading term of $F$ also varies slowly at infinity,
and the reciprocals $1/F(n)$ alone give large clusters.
Unless otherwise specified, $n$ is monic of degree $\kappa\ge\kappa_0(F)$ and
$\rho=\rho_\kappa$. We count pairs $(n,a)$ as in Section~\ref{sec:duality}.

\subsection{Exceptional polynomials and ramification}\label{sec:contact}\label{sec:contactpair}

\begin{lemma}\label{lem:excform}
For $F\in K[X]$ of degree $k\ge1$,
\[
 p\nmid k\ \text{ and }\ F'\mid F
 \quad\Longleftrightarrow\quad
 F=(X-\xi)^r F_0(X^p),\qquad \xi\in K,\quad F_0\in K[X],\quad 1\le r<p .
\]
In this case $r\equiv k\pmod p$ and $(X-\xi)F'=kF$.
\end{lemma}

\begin{proof}
On the left, $F/F'$ is linear with leading coefficient $1/k$.
Writing it as $(X-\xi)/k$ and comparing coefficients in
$(X-\xi)F'=kF$ shows that only powers $(X-\xi)^i$ with $i\equiv k\pmod p$
occur in $F$. Now use $(X-\xi)^p=X^p-\xi^p$. The converse follows by differentiation.
\end{proof}

\begin{definition}\label{def:contact}
Recall that a nonconstant $G\in K[X]$ is \emph{flat of order $\ell$} for $F$ if
\begin{equation}\label{eq:flatG}
 \gcd(G,F)=1,\qquad G^{\ell-j}\mid F^{[j]}\quad(1\le j<\ell).
\end{equation}
The largest such order is $\ell(F)$. We may take $G$ irreducible,
since every nonconstant factor satisfies the same conditions.
\end{definition}

\begin{proposition}\label{prop:contactbasic}
Let $F\in K[X]$ have degree $k\ge1$.
\begin{enumerate}[label=\textup{(\alph*)}]
\item $1\le\ell(F)\le k$.
\item $\ell(F)\ge2$ exactly when $F'=0$ or some irreducible factor of $F'$ does not divide $F$.
\item If $\xi$ is separable over $K$ and $F(\xi)\ne0$, its minimal polynomial is flat of order $e_F(\xi)$.
\item For $p>k$ one has
$\ell(F)=\max_{\xi\in\overline K,\ F(\xi)\ne0} e_F(\xi)$, as in \cite{BCLZ}.
Then $\ell(F)=1$ exactly for $F=c(X-\xi_0)^k$ with $c,\xi_0\in K$.
\end{enumerate}
\end{proposition}

\begin{proof}
The first two claims follow from \eqref{eq:flatG} and $F^{[k]}=c_k\ne0$.
For (c), write $e=e_F(\xi)$. The expansion of $F$ at $\xi$ starts with
$F(\xi)$ followed by terms of degree at least $e$.
Thus $(X-\xi)^{e-j}\mid F^{[j]}$ for $1\le j<e$.
Multiplying over the distinct conjugates gives (c).
Conversely each root of a flat polynomial of order $\ell$ has nonzero
image and ramification index at least $\ell$.

For $p>k$, every critical point is separable since $\deg F'=k-1<p$.
This gives the maximum in (d). If $F$ has $s$ distinct roots, they
account for $k-s$ zeros of $F'$ with multiplicity, since each multiplicity
drops by one. Thus $\ell(F)=1$ exactly when $s=1$, and then the coefficient
of $X^{k-1}$ gives $\xi_0\in K$.
\end{proof}

\begin{remark}[Small characteristic]\label{rem:charp}
(i) If $F\in K[X^p]$ is nonconstant, then $\ell(F)\ge p$.
For $k=uv$ with $u=p^e$ and $p\nmid v$, the first nonconstant term in
$(X+Y)^k=(X^u+Y^u)^v$ is $vX^{k-u}Y^u$. Hence $\ell(X^k)=u$.

(ii) For $F=X^p-X$ we have $F'=-1$ and $\ell(F)=1$.

(iii) For $F=X^{p+1}-tX+1$ the polynomial $G=F'=X^p-t$ is irreducible
and inseparable. It is flat of order two since $F=XG+1$.

(iv) For $F=X^u(X^r-1)$ with $u=p^e>1$, $r\ge2$ and $p\nmid r$,
we have $F'=rX^{u+r-1}$. Thus $\ell(F)=1$ although $F'\nmid F$.
In characteristic three, $X^3(X^2-1)$ and $X^2(X-1)^3$ both have degree
five and $\ell=1$. Only the second is exceptional.
\end{remark}

\subsection{Exact counts at rational centres}\label{sec:hankelalg}

\begin{proposition}\label{prop:rational}
Let $R$ be monic of degree $\kappa$, $y\in V_\kappa$ prime to $R$,
$c\in\F_q^\times$ and $\lambda_F$ the leading coefficient of $c_k$.
At the critical scale,
\[
 \alpha=\frac yR-\lambda_F^{-1}c\,t^{-\rho-\kappa}
 \quad\Longrightarrow\quad
 P_\kappa(\alpha)=\#\{x\in A/RA:yF(x)=c\}.
\]
\end{proposition}

\begin{proof}
Both $\lambda_F^{-1}c\,t^{-\rho-\kappa}F(n)$ and $c/R$ have leading term
$ct^{-\kappa}$. Thus $|\alpha F(n)-a|<q^{-\kappa}$ is equivalent to
$|yF(n)-c-Ra|<1$, or $Ra=yF(n)-c$. Such an $a$ is automatically prime
to $F(n)$ and of degree less than $\rho$. Finally $n=R+x$ runs once
through the residue classes modulo $R$.
\end{proof}

\begin{examples}\label{ex:hankel}
Take $y=c=1$ in Proposition~\ref{prop:rational}.

(i) For $F=X^2$ and odd $q$, the solutions are $x=1-2\iota$ with
$\iota^2=\iota$ in $A/RA$. Each local factor has two idempotents,
giving $2^{\omega(R)}$ fractions. More generally, for $F=X^k$ and
$k\mid q-1$ the $k$ simple roots of unity give $k^{\omega(R)}$ fractions.

(ii) For $F=(X^2-1)^s+1$, $s\ge2$, and odd $q$, set
$R_1=\prod_{\pi^a\parallel R}\pi^{\lceil a/s\rceil}$.
The condition on $x$ is $x^2\equiv1\pmod{R_1}$, so each choice of signs
lifts through the nilpotent ideal $R_1A/RA$ to give
\[
 P_\kappa(\alpha)=2^{\omega(R)}q^{\kappa-\deg R_1}.
\]
Take $R=b^st^i$ with $\kappa=s\deg b+i$, $0\le i<s$. Then
$\deg R_1=\lceil\kappa/s\rceil$. Choosing $b$ with many prime factors
as in Proposition~\ref{prop:rate} gives
\[
 M_F(\kappa)\ge q^{\kappa-\lceil\kappa/s\rceil}
 2^{(1+o(1))\kappa/(s\log_q\kappa)}.
\]
For $p>2s$ the critical points $\pm1,0$ have indices $s,s,2$,
respectively, and $F(\pm1)=1$. Hence $\ell(F)=s$, and the power of two
gives an unbounded gain over Theorem~\ref{thm:lowerFF}(a).
\end{examples}

\subsection{Congruences and reduced fractions}\label{sec:congruence}

The main difficulty when $F(y)$ and the modulus have a common factor
is to keep the fractions reduced. We choose the centre by averaging.

\begin{lemma}\label{lem:cong}
Let $b$ be monic of positive degree, $a_0,H\ge0$ and $L,S\ge1$ integers
with $L\deg b\le\kappa$ and $S\deg b>H$. Suppose that for some $y\in A$
\begin{equation}\label{eq:flat}
 F(y)=b^{a_0}U,\quad \gcd(U,b)=1,\qquad
 F(y+b^Lw)\equiv F(y)\pmod{b^{a_0+S}}\quad(w\in A).
\end{equation}
Some ball of radius $q^{-\rho-H}$ contains at least
$q^{\kappa-L\deg b}\varphi(b)/|b|$ reduced fractions with
$n\equiv y\pmod{b^L}$. For $a_0=0$ the factor $\varphi(b)/|b|$ may be omitted.
\end{lemma}

\begin{proof}
Choose $c_0$ of degree less than $S\deg b$ inverse to $U$ modulo $b^S$.
Put $c=c_0+b^Sv$, using $v=0$ if $a_0=0$ and $v\in V_{\deg b}$ otherwise.
For the $q^{\kappa-L\deg b}$ admissible $n$, we have
\begin{equation}\label{eq:clusterid}
 a_n=\frac{cF(n)/b^{a_0}-1}{b^S}\in A,\qquad
 \frac{a_n}{F(n)}=\frac{c}{b^{a_0+S}}-\frac1{b^SF(n)} .
\end{equation}
The centre belongs to $\T$ and the error is less than $q^{-\rho-H}$.
Any common prime of $a_n,F(n)$ divides $b^{a_0}$.
When $a_0>0$, varying $v$ adds $vF(n)/b^{a_0}\equiv vU\pmod b$ to the
initial numerator. Thus for each $n$ exactly $\varphi(b)$ choices make it
prime to $b$. Averaging over $v$ proves the claim.
\end{proof}

\begin{lemma}\label{lem:card}
For any fixed nonzero $J\in A[X]$, a positive proportion of monic $z$ of
each sufficiently large degree $j$ satisfy $\varphi(J(z))/|J(z)|\gg_{J,q}1$.
In particular,
\[
 \sum_{\substack{n\ \mathrm{monic}\\\deg n=\kappa}}\varphi(F(n))
 \gg_{F,q} q^{\kappa+\rho}\qquad(\kappa\ \text{large}).
\]
\end{lemma}

\begin{proof}
Average $\sum_{\pi\mid J(z)}|\pi|^{-1}$ over these $z$.
The primes dividing the content of $J$ contribute $O(1)$.
For any other prime of degree at most $j$, uniformity modulo $\pi$
gives probability at most $\deg_X J/|\pi|$ of divisibility.
Their mean contribution is bounded since $\sum_\pi|\pi|^{-2}<\infty$.
There are $O(1)$ larger prime factors since $\deg J(z)=O(j)$.
Thus for at least half the $z$ the sum is bounded. Since
$-\log(1-x)\le 2x$ for $0\le x\le1/2$, the product
$\prod_{\pi\mid J(z)}(1-|\pi|^{-1})$ is bounded below.
Apply this to $J=F$.
\end{proof}

\begin{lemma}\label{lem:modulus}
Let $G\in A[X]$ be primitive and irreducible over $K$, and let $U_0\in A[X]$
be prime to $G$ over $K$. Let $a\ge1$ be an integer, with $a=1$ if $G$ is inseparable.
For every $D\ge0$ there are a monic $b$ and a $y\in A$ with
\[
 D<\deg b\le D+O(1),\qquad G(y)=b^a W,\qquad
 \gcd(b,WU_0(y))=1,\qquad \varphi(b)/|b|\gg1 .
\]
\end{lemma}

\begin{proof}
For $a=1$ choose a nonzero $\Delta\in A$ in the ideal $(G,U_0)$
of $A[X]$ and fix $y_0$ with $w=G(y_0)\ne0$. Put
\[
 y=y_0+w^2\Delta z,\qquad J(z)=G(y)/w\equiv1\pmod{w\Delta}.
\]
Take $b$ to be the monic associate of $J(z)$. It is prime to $w\Delta$
and hence to $U_0(y)$. For monic $z$ of large degree $j$,
$\deg b=j\deg_X G+O(1)$ with a fixed additive constant.
Choose the least such $j$ giving $\deg b>D$, then use Lemma~\ref{lem:card}.

For separable $G$, apply this construction to $U_0G'$ and fix a prime
$\pi\mid b$. The root modulo $\pi$ is simple and $U_0$ is a unit there.
Now take $b=\pi^i$ with $i=\lfloor D/\deg\pi\rfloor+1$.
A simple root modulo $\pi^j$ lifts uniquely to a root modulo $\pi^{j+1}$,
since $G(y+\pi^jz)\equiv G(y)+\pi^jzG'(y)\bmod\pi^{j+1}$.
Lift to a root modulo $\pi^{ai}$, then choose any lift except the
unique root modulo $\pi^{ai+1}$. This gives the required $y$.
\end{proof}

\subsection{Ramification and the size of a cluster}\label{sec:clusters}

Write $v_G$ for multiplicity in $K[X]$, with $v_G(0)=\infty$. For $G$
as in Lemma~\ref{lem:modulus}, let $m=v_G(F)$ and write $F=G^mU_0$.

\begin{proposition}\label{prop:flatcluster}
Let $a,L,S$ be positive integers, with $a=1$ if $G$ is inseparable.
Suppose
\begin{equation}\label{eq:aLS}
 a\bigl(v_G(F^{[j]})-m\bigr)+jL\ge S\qquad(1\le j\le k).
\end{equation}
There is a constant $C$ such that for every integer $H$ with
$0\le(L/S)H\le\kappa-C$, some ball of radius $q^{-\rho-H}$
contains at least $q^{\kappa-(L/S)H-C}$ fractions.
\end{proposition}

\begin{proof}
Apply Lemma~\ref{lem:modulus} with $D=H/S$. Thus $F(y)=b^{am}U$
with $\gcd(U,b)=1$ and $L\deg b\le\kappa$ for sufficiently large $C$.
By Gauss's lemma $F^{[j]}(y)$ is divisible by
$b^{a v_G(F^{[j]})}$ whenever $F^{[j]}\ne0$.
Hence every term in
\[
 F(y+b^Lw)-F(y)=\sum_{j=1}^k F^{[j]}(y)b^{jL}w^j
\]
is divisible by $b^{am+S}$. Lemma~\ref{lem:cong} applies with $a_0=am$.
\end{proof}

\begin{remark}\label{rem:affine}
Here the congruence holds coefficientwise in $w$, so it survives extension
of the constant field. At $H=\kappa$, the algebraic set of the ball in
Section~\ref{sec:bezout} therefore contains an affine space of dimension $\kappa-L\deg b$.
For $m=0$ every $\F_q$-point of this space gives a reduced fraction.
\end{remark}

\begin{proposition}\label{prop:three}
Condition \eqref{eq:aLS} holds in the following cases.
\begin{enumerate}[label=\textup{(\Alph*)}]
\item If $G$ is flat of order $\ell\ge2$, take $(a,L,S)=(1,1,\ell)$.
\item If $m>0$, $v_G(F')>m$ and $G$ is inseparable, take
$(1,1,2)$ for $p\ge3$ and $(1,2,3)$ for $p=2$.
\item If $m>0$, $v_G(F')>m$, $F'\ne0$ and $G$ is separable, then $p\mid m$.
Let $u$ be the largest power of $p$ dividing $m$. Take
\[
 \nu=\min_{1\le j<u}\bigl(j+v_G(F^{[j]})-m\bigr),\qquad
 (a,L,S)=(u-1,u+\nu-1,u\nu).
\]
Here $2\le\nu<\infty$ and $1-L/S=(1-1/u)(1-1/\nu)$.
\end{enumerate}
\end{proposition}

\begin{proof}
(A) is \eqref{eq:flatG}. In (B), $G(X+Y)-G(X)$ is divisible by $Y^p$.
Thus in the coefficient of $Y^j$ at most $\lfloor j/p\rfloor$ of the
$m$ factors $G$ can contribute nonconstant terms, giving
$v_G(F^{[j]})\ge m-\lfloor j/p\rfloor$.
For $j\ge2$ this gives $jL-\lfloor j/p\rfloor\ge S$ with the stated
choices. For $j=1$ use $v_G(F')>m$.

In (C), differentiating $G^mU_0$ would give $v_G(F')=m-1$ if $p\nmid m$.
Since $G^m$ is a $u$-th power, $v_G(F^{[j]})\ge m$ for $j<u$.
Together with $m<v_G(F')<\infty$ this yields $2\le\nu<\infty$.
For every $j$ we have $v_G(F^{[j]})\ge m-j$ by counting factors again.
Thus the left side of \eqref{eq:aLS} is
\[
 (u-1)\bigl(j+v_G(F^{[j]})-m\bigr)+j\nu
 \ \ge\ \begin{cases}
 (u-1)\nu+\nu & (j<u),\\
 j\nu & (j\ge u).
 \end{cases}
\]
Both bounds are at least $u\nu$.
\end{proof}

\begin{theorem}[Clusters at every scale]\label{thm:lowerFF}
For $\kappa\ge C$ and in each row of the table,
\begin{equation}\label{eq:scalecluster}
 \max_\alpha P_\kappa(\alpha)\ge
 q^{\kappa-(N_0-B)/J-C}
 \qquad(B\le N_0\le B+J\kappa-C),
\end{equation}
where $C$ depends only on $F,q$ and $\beta_p=\max\{1/3,(p-1)/(2p)\}$.
\[
 \begin{array}{clcc}
 \toprule
 &\text{Hypothesis}&B&J\\ \midrule
 \textup{(a)}&\ell=\ell(F)\ge2 &\rho&\ell\\
 \textup{(b)}&p\nmid k,\ F'\nmid F &\rho&(1-\beta_p)^{-1}\\
 \textup{(c)}&d_*=d_*(F)\le k-2 &(k-d_*)\kappa&k\\
 \bottomrule
 \end{array}
\]
At $N_0=\rho+\kappa$ the respective exponents, up to $O(1)$, are
$(1-1/\ell)\kappa$, $\beta_p\kappa$ and $(1-(d_*+1)/k)\kappa$.
\end{theorem}

\begin{proof}
For (a) and (b) put $H=N_0-\rho$. We may increase $C$ throughout,
so the stated range ensures $H/J\le\kappa-C'$ for any fixed constant
$C'$ required in Proposition~\ref{prop:flatcluster}. In (a) take a primitive irreducible
factor of a flat polynomial of order $\ell$ and use Propositions~\ref{prop:flatcluster} and~\ref{prop:three}(A).

For (b), choose a primitive irreducible $G$ with $v_G(F')>m=v_G(F)$.
It suffices to have $1-L/S\ge\beta_p$. If $m=0$, (A) gives $1/2$.
For $m>0$ and $G$ inseparable, (B) gives $1/2$ or $1/3$ as required.
Otherwise (C) gives at least $(p-1)/(2p)$, and at least $3/8$ if
$p=2$ and $u\ge4$. When $p=u=2$, $F'\in K[X^2]$ has only roots of
even multiplicity over $\overline K$. Since $G$ is separable,
$v_G(F')$ is even, so $v_G(F')\ge m+2$ and $\nu\ge3$.
This gives the remaining bound $1/3$.

For (c) we give a direct version of the shifted monomial construction
of \cite{BCLZ}. Choose $h\in K$ attaining $d_*$ and clear denominators to obtain
\[
 S(X)=D\bigl(F(X)-c_k(X-h)^k\bigr)\in A[X],\qquad 0\ne D\in A .
\]
Since $F(h)\ne0$, $F$ and $S$ are coprime over $K$.
Choose $0\ne\Delta\in (F,S)\cap A$ and $n_0\in A$ with $s=S(n_0)\ne0$.
On $n\equiv n_0\pmod{s\Delta}$ we have
\[
 r(n):=S(n)/s\in A,\qquad r(n)\equiv1\pmod\Delta,\qquad \gcd(r(n),F(n))=1,
\]
since every common prime would divide $\Delta$.
Fix a prime $\pi\nmid s\Delta D$ at which $h$ is integral. For $b=\pi^i$,
impose also $n\equiv h\pmod b$. Taking $y\equiv D/s\pmod{b^k}$ of least
degree gives $yF(n)\equiv r(n)\pmod{b^k}$. We thus have reduced fractions
\[
 \frac{a_n}{F(n)}=\frac y{b^k}-\frac{r(n)}{b^kF(n)},\qquad
 a_n=\frac{yF(n)-r(n)}{b^k}\in A .
\]
For all large $\kappa$, the degree of the error $r(n)/(b^kF(n))$ is
$-(k-d_*)\kappa-k\deg b$ plus a fixed constant. Take the least $i\ge1$
making this degree less than $-N_0$. Then $\deg b=(N_0-B)/k+O(1)$ and
$\deg(bs\Delta)\le\kappa$ for large enough $C$.
The Chinese remainder theorem gives $q^{\kappa-\deg(bs\Delta)}$ choices
of $n$, as required.
\end{proof}

\begin{example}[Ramification over zero]\label{ex:overzero}
For $F=X^u(X^r-1)$ as in Remark~\ref{rem:charp}(iv), take $G=X$.
For $1\le j<u$, $F^{[j]}=\binom rj X^{u+r-j}$, so $\nu=r$ in
Proposition~\ref{prop:three}(C). This gives
$M_F(\kappa)\gg q^{(1-1/u)(1-1/r)\kappa}$ even though $\ell(F)=1$.

Explicitly, for large $\kappa$ take $i=\lceil(\kappa+2)/(ur)\rceil$, $A_0=(u-1)i$, $B_0=ri$ and
\[
 n=t^{A_0}y,\qquad y=1+t^{B_0}w,\qquad
 w\ \text{monic of degree }\kappa-A_0-B_0 .
\]
Then $F(n)=t^{uA_0}U(y)$ where $U(y)=y^u(t^{rA_0}y^r-1)$.
Since $uB_0=rA_0+B_0\ge\kappa+2$, $U(y)\equiv U(1)\pmod{t^{\kappa+2}}$.
Choose $c\in V_{\kappa+2}$ with $cU(1)\equiv1+t^{\kappa+1}\pmod{t^{\kappa+2}}$.
For $\alpha=c/t^{uA_0+\kappa+1}$ we get
\[
 a_n=\frac{cU(y)-1}{t^{\kappa+1}}\equiv1\pmod t,\qquad
 \alpha F(n)-a_n=t^{-\kappa-1}.
\]
Thus all $q^{\kappa-A_0-B_0}$ fractions are reduced and in one critical ball.
\end{example}

\subsection{Clusters from Frobenius}\label{sec:frobenius}

\begin{proposition}\label{prop:frobeniusInfinity}
Suppose $k=uv$, $u=p^e>1$ and $p\nmid v$. For large $\kappa$,
\[
 M_F(\kappa)\ge q^{\kappa-\lfloor\kappa/u\rfloor}
 =q^{\lceil(1-1/u)\kappa\rceil}.
\]
Consequently $D_F(\kappa,\rho+\kappa)\ge NQ^{1-1/u}$.
\end{proposition}

\begin{proof}
Let $n_0=t^\kappa$ and $n=n_0+h$ with $h\in V_{\kappa-\lfloor\kappa/u\rfloor}$.
For $h\ne0$ put $d=\kappa-\deg h>\kappa/u$. Factoring out $h$ gives
$\deg(n^j-n_0^j)\le j\kappa-d$ for $1\le j<k$, while
\[
 n^k-n_0^k=(n^v-n_0^v)^u,\qquad
 \deg(n^k-n_0^k)\le k\kappa-ud<(k-1)\kappa .
\]
Thus $\deg(F(n)-F(n_0))<\rho-\kappa$ once $d$ exceeds the fixed
differences $\deg c_j-\deg c_k$ for $j<k$.
All $1/F(n)$ lie in the critical ball around $1/F(n_0)$.
Apply Lemma~\ref{lem:dualFF}.
\end{proof}

\begin{corollary}\label{cor:pr}
For the same $k=uv$ and every $\kappa\ge1$,
\[
 M_{X^k}(\kappa)\ge q^{\kappa-\lfloor\kappa/u\rfloor}.
\]
In particular this exceeds $k^\kappa$ if $q^{1-1/u}>k$, as for $q=9$, $k=3$.
\end{corollary}

\begin{proof}
The leading term estimate in Proposition~\ref{prop:frobeniusInfinity}
holds for every $\kappa$, and here there are no lower terms.
\end{proof}

The congruence construction gives a second cluster.
Proposition~\ref{prop:rational} with $R=t^\kappa$ and $y=c=1$ counts
at least $q^{\kappa-\lceil\kappa/u\rceil}$ solutions by taking
$x\equiv1\pmod{t^{\lceil\kappa/u\rceil}}$.

\begin{example}\label{ex:artinSchreier}
For $F=X^p-X$ the difference is $h^p-h$.
For every $\kappa\ge1$ the construction gives
$q^{\lceil(1-1/p)\kappa\rceil}$ pairs and exactly $1/p$ as many
distinct fractions, since the kernel is $\F_p$.
\end{example}

\subsection{From clusters to the large sieve}\label{sec:prooflower}

\begin{proof}[Proof of Theorem~\ref{main:size}]
Lemma~\ref{lem:dualFF} gives $D_F=N\max_\alpha P(\alpha)$.
For large $Q_0$ at least one fraction exists, and averaging over the $N$
balls gives, by Lemma~\ref{lem:card},
\[
 D_F\ge\max\{N,\#\mathcal X_F(Q_0)\}\gg N+Q^{k+1}.
\]
For a row of Theorem~\ref{thm:lowerFF} with $\kappa=Q_0$, write
$B=(k-d)Q_0+O(1)$. Multiplying \eqref{eq:scalecluster} by $N$ gives
\[
 D_F\gg Q^{1+(k-d)/J}N^{1-1/J}.
\]
This holds at every scale. Below the indicated range the right side is
$O(Q^{k+1})$, and above it the right side is $O(N)$.
Substituting the three pairs
$(d,J)=(0,\ell),(0,(1-\beta_p)^{-1}),(d_*,k)$ gives the asserted terms.
When $\ell=1$ or $d_*=k-1$ the corresponding term is already bounded
by $Q^{k+1}+N$. The critical bounds follow from the same theorem
and Proposition~\ref{prop:frobeniusInfinity}.
\end{proof}

\subsection{Exact maxima for Frobenius powers}\label{sec:frobexact}

Let $F=X^u+C$, $u=p^e>1$, $C\in A$. The identity
$F(X+Y)=F(X)+Y^u$ gives $\ell(F)=u$ and makes the conditions on a
difference $h$ of two parameters linear in the coefficients of $h^u$.

\begin{proposition}\label{prop:frobexact}
For $\rho=u\kappa>\deg C$, $\kappa\ge1$ and $\rho\le N_0\le2\rho$, put
$r=\lfloor N_0/u\rfloor-\kappa$. Then
\[
 \max_\alpha P_\kappa(\alpha)=q^{\kappa-r}.
\]
In particular $M_F(\kappa)=q^{\kappa-\lfloor\kappa/u\rfloor}$.
\end{proposition}

\begin{proof}
For $n=t^\kappa$ and $h\in V_{\kappa-r}$,
\[
 \left|\frac1{F(n+h)}-\frac1{F(n)}\right|
 =q^{-2\rho}|h|^u\le q^{-u(\kappa+r+1)}<q^{-N_0}.
\]
For the upper bound take a counted fraction $\alpha=a/F(n)$ as centre.
Each $n+h$ contributes at most one numerator $a'$, as $N_0\ge\rho$.
Since $|\alpha h^u-(a'-a)|<q^{\rho-N_0}$, every such $h$ lies in $K_r$,
where the nested $\F_q$-subspaces
\[
 K_i=\{h\in V_\kappa:c_j(\alpha h^u)=0\ (1\le j\le ui)\},
 \qquad 0\le i\le\kappa,
\]
are linear by additivity and $(\lambda h)^u=\lambda^uh^u$.

We prove $\dim K_i\le\kappa-i$ by induction. It holds at $i=0$ and carries
over whenever $K_i\subsetneq K_{i-1}$. In case of equality we show that
$K_i\cap V_i=0$. Indeed, multiplication by $t$ shifts the conditions by
$u$ places, so $h\in K_i$ implies $th\in K_{i-1}=K_i$ whenever $th\in V_\kappa$.
If $0\ne g\in K_i\cap V_i$ has degree $d<i$, then
$t^m g\in K_i$ for $0\le m\le\kappa-1-d$. Hence the coefficients
$c_j(\alpha g^u)$ vanish for $um<j\le u(m+i)$ throughout this range of $m$.
These intervals cover $1\le j\le u\kappa=\rho$.
A nonzero remainder of $ag^u$ modulo $F(n)$ would give a nonzero coefficient
in this range. Thus $F(n)\mid ag^u$, impossible since $\gcd(a,F(n))=1$
and $\deg g^u<\rho$. This proves the dimension bound and gives
$P_\kappa(\alpha)\le\#K_r\le q^{\kappa-r}$.
\end{proof}

For $N_0>2\rho$ the maximum remains one by separation.
For $N_0<\rho$ the reciprocals may miss the largest cluster.
For example, take $q=u=\kappa=2$, $C=0$ and $N_0=3$.
The ball about zero contains just the four reciprocals. In the ball about
$1/t$, for $n=t^2+ct+d$, the possible numerators are $t^3+ct+e$
with $e\in\F_2$. Both choices are reduced for $n=t^2+t+1$
and one for each of the other three $n$, giving five fractions.

\begin{corollary}\label{cor:frobD}
For $F=X^u+C$ as above and all $Q_0,N_0\ge1$,
\[
 D_F(Q_0,N_0)\le c_F\bigl(Q^{u+1}+N+Q^2N^{1-1/u}\bigr),
\]
with $c_F$ depending on $F,q$ and $c_{X^u}=2q$. For all sufficiently large
$Q_0$ the two sides are comparable, uniformly in $N_0$.
\end{corollary}

\begin{proof}
The lower bound is Theorem~\ref{main:size}(b) with $\ell=k=u$.
For the upper bound set aside the $E=O_{F,q}(1)$ fractions with
$\kappa<\kappa_0(F)$. When $C=0$ take $E=0$ and include $0/1$ below.

Degrees with $2u\kappa\le N_0$ contribute at most one fraction in total
by separation, since the monic denominator $n^u+C$ determines $n$.
For $u\kappa\le N_0<2u\kappa$, Proposition~\ref{prop:frobexact} gives
$q^{2\kappa-\lfloor N_0/u\rfloor}$ as an upper bound.
For $u\kappa>N_0$, Lemma~\ref{lem:trivialFF} gives $q^{(u+1)\kappa-N_0}$.
Summing both geometric series yields
\[
 P(\alpha)\le E+1+\tfrac43 qQ^2N^{-1/u}+\tfrac87 Q^{u+1}/N .
\]
Now use Lemma~\ref{lem:dualFF} with $c_F=2q+E$.
\end{proof}

\section{Explicit bounds from B\'ezout's inequality}\label{sec:bezout}

A ball imposes polynomial equations on the coefficients of $n$. We need
to control the components of their zero set only where the associated
fraction is reduced. At these points the logarithmic derivative $F'/F$
determines the Jacobian.

\subsection{The equations of a ball}\label{sec:tangentFF}
Fix $\alpha\in\T$ and $\kappa\ge1$. Assume that $\deg F(n)=\rho$ and
$\deg F'(n)\le\rho-\kappa$ for monic $n$ of degree $\kappa$.
Both conditions hold for $\kappa\ge\kappa_0(F)$ by \eqref{eq:rho}.
Suppose $N_0>\rho$ and put $r=\min(\kappa,N_0-\rho)$. In the affine
space $t^\kappa+V_\kappa$ of monic polynomials define
\[
 \Phi_i(n)=c_i\bigl(\alpha F(n)\bigr)\quad(1\le i\le r),\qquad
 \mathcal Z_r=V(\Phi_1,\dots,\Phi_r)\subset\mathbb A^\kappa.
\]
Each $\Phi_i$ is a polynomial of degree at most $k$ in the $\kappa$
free coefficients of $n$. A fraction in the ball satisfies
$|\alpha F(n)-a|<q^{\rho-N_0}\le q^{-r}$, so $n\in\mathcal Z_r$
and $a=[\alpha F(n)]$. Thus $P_\kappa(\alpha)$ counts distinct
points $n$ over $\F_q$, which we call \emph{counted points}.

\begin{proposition}[local dimension bound]\label{prop:tangent}\label{prop:dimV}
At a counted point $n$ the kernel of the Jacobian is
\[
 T_n=\{h\in V_\kappa:\deg[haF'(n)]_{F(n)}<\rho-r\},
\]
where $[\,\cdot\,]_g$ denotes the remainder modulo $g$.
If the ball contains a counted point, let $E$ be the largest dimension
of a geometric irreducible component of $\mathcal Z_r$ through such a point.
Then
\[
 P_\kappa(\alpha)\le k^r q^E,\qquad E\le\max_n\dim T_n
\]
with the maximum over counted points. In particular the points with
$T_n=0$ are isolated and number at most $k^r$.
\end{proposition}

\begin{proof}
For $h\in V_\kappa$ the differential of $\Phi_i$ is
\[
 d\Phi_i(n)h=c_i(\alpha h F'(n))
           =c_i\!\left(\frac{haF'(n)}{F(n)}\right).
\]
Indeed $|hF'(n)|<q^\rho$, so replacing $\alpha$ by $a/F(n)$ changes
the argument by less than $q^{-r}$. Vanishing for $1\le i\le r$
means that the fractional part of $haF'(n)/F(n)$ has absolute value
less than $q^{-r}$, giving the formula for $T_n$.

Every component $Z$ through $n$ has dimension at most $\dim T_n$
by \ref{G:tangent}. By \ref{G:affine} it contains at most
$(\deg Z)q^{\dim Z}$ points over $\F_q$. After we discard identically
zero equations, \ref{G:bezout} gives $\sum_Z\deg Z\le k^r$.
\end{proof}

We will also use this proof with $\alpha$ and the numerators over
$\overline{\F}_q$, still counting only $n$ over $\F_q$. We then take
the kernel over $\overline{\F}_q$ and use \ref{G:affine} for components
over that field.

\begin{example}\label{ex:kappa1}
Take $F=X^2$, $\kappa=1$, $N_0=3$ and $\alpha\in\T$, and put
$\alpha_i=c_i(\alpha)$. For $n=t+x$ we obtain
\[
 \alpha_1x^2+2\alpha_2x+\alpha_3=0,\qquad
 a=\alpha_1 t+\alpha_2+2\alpha_1x.
\]
In odd characteristic an identically zero equation forces $a=0$,
so no point is counted. In characteristic two, $\alpha=t^{-2}$
gives the zero equation and $a=1$ for every $x\in\F_q$.
\end{example}

\subsection{Exceptional polynomials}\label{sec:singleroot}\label{sec:beyond}
For exceptional $F$ the identity $F'/F=k/(X-\xi)$ reduces the
tangent calculation to multiplication by a unit in a residue ring.

\begin{proposition}\label{prop:excbezout}
Write $\xi=u_0/v_0$ in lowest terms with $v_0$ monic, and put
$\delta=\deg v_0$. Under the degree assumptions of
Section~\ref{sec:tangentFF}, suppose $\kappa+\delta>\deg u_0$.
For $N_0>\rho$,
\[
 \dim T_n\le\kappa-r+\delta,\qquad
 P_\kappa(\alpha)\le k^r q^{\kappa-r+\delta}.
\]
The dimension bound holds at every counted point and is an equality
if $\delta=0$. In particular
$M_F(\kappa)\le q^\delta k^\kappa$.
\end{proposition}

\begin{proof}
Set $f=v_0n-u_0$. By Lemma~\ref{lem:excform} and Proposition~\ref{prop:tangent},
\[
 \frac{haF'(n)}{F(n)}=\frac{kv_0ah}{f},\qquad
 T_n=\{h\in V_\kappa:\deg[kv_0ah]_f<\kappa+\delta-r\}.
\]
Gauss's lemma gives $v_0X-u_0\mid F$ in $A[X]$, so $f\mid F(n)$.
Hence both $a$ and $v_0$ are prime to $f$, and $k\ne0$ in $\F_q$.
Multiplication by $kv_0a$ permutes the residues modulo $f$.
As $\deg f=\kappa+\delta$, its restriction to $V_\kappa$ is injective
and is surjective for $\delta=0$. This proves the dimension claim,
and Proposition~\ref{prop:tangent} gives the count.
\end{proof}

\subsubsection*{Power moduli}\label{sec:bezoutproof}
\begin{theorem}\label{thm:bezout}
Let $F=b(X-\theta)^k$ with $b,\theta\in A$, $b\ne0$ and $p\nmid k$.
Suppose $\kappa>\deg\theta$ and put $\beta=\deg b$, $\rho=\beta+k\kappa$.
For every $\alpha$,
\[
 \begin{array}{cll}
 \textup{(a)} & N_0\ge\beta+2k\kappa & P_\kappa(\alpha)\le 1,\\
 \textup{(b)} & N_0\ge\rho+\kappa & P_\kappa(\alpha)\le k^\kappa,\\
 \textup{(c)} & \rho<N_0<\rho+\kappa
          & P_\kappa(\alpha)\le k^{N_0-\rho}q^{\rho+\kappa-N_0},\\
 \textup{(d)} & N_0\le\rho & P_\kappa(\alpha)\le q^{\rho+\kappa-N_0}.
 \end{array}
\]
In particular
\[
 D_{X^k}(Q_0,N_0)\le
 \frac{k^{Q_0+1}-1}{k-1}\max(Q^{k+1},N)
 <\frac{k}{k-1}Q^{\log_q k}(Q^{k+1}+N).
\]
\end{theorem}

\begin{proof}
For (a), the difference of two fractions has denominator dividing
$b(n-\theta)^k(n'-\theta)^k$, so has absolute value at least
$q^{-\beta-2k\kappa}$ if nonzero. Equal fractions determine the same monic
$(n-\theta)^k$, hence the same $n$. Parts (b) and (c) follow from
Proposition~\ref{prop:excbezout} with $v_0=1$. For (d) each $n$
allows at most $q^{\rho-N_0}$ numerators by the coset argument in
Lemma~\ref{lem:trivialFF}.
The case $\kappa=0$, if allowed, follows directly by counting numerators.

For $X^k$, at $N_0^*=(k+1)Q_0$ parts (a) and (b) give
$P(\alpha)\le\sum_{\kappa=0}^{Q_0} k^\kappa$, including the single
fraction for $n=1$. A ball at any scale $N_0$ is covered by
$q^{\max(0,N_0^*-N_0)}$ balls at scale $N_0^*$. Now apply
Lemma~\ref{lem:dualFF}.
\end{proof}

\begin{corollary}\label{cor:largeq}
If $\eps>0$, $p\nmid k$ and $q\ge k^{1/\eps}$, then
$D_{X^k}(Q_0,N_0)\le\frac{k}{k-1}Q^\eps(Q^{k+1}+N)$.
\end{corollary}

\begin{proof}[Proof of Theorem~\ref{main:bezout}]
For $X^k$ this is Theorem~\ref{thm:bezout}. For general exceptional $F$,
take $N_0^*=\deg c_k+(k+1)Q_0$. Proposition~\ref{prop:excbezout} gives
\[
 P(\alpha)\le O_{F,q}(1)+q^\delta\sum_{\kappa=1}^{Q_0} k^\kappa
 \ll_{F,q} k^{Q_0}
\]
at this scale. The first term accounts for the finitely many degrees
excluded by the hypotheses. The same covering argument gives
$D_F\ll_{F,q}k^{Q_0}\max(|c_k|Q^{k+1},N)$.
\end{proof}

\begin{example}[two quintics]\label{ex:quintics}
Over $\F_{243}$ the polynomials $F_1=X^3(X^2-1)$ and
$F_2=X^2(X-1)^3$ both have $\ell(F_i)=1$. Example~\ref{ex:overzero}
gives $M_{F_1}(\kappa)\ge q^{\kappa/3-C}$. For $F_2$ we have
$\xi=0$, so $M_{F_2}(\kappa)\le5^\kappa$ by
Proposition~\ref{prop:excbezout}. Since $5^3<243$, the pair
$(k,\ell(F))$ cannot determine the growth of $M_F$.
\end{example}

\emph{Limits of the dimension argument.}
For $F=(tX-1)^2$ in odd characteristic take $n=t^\kappa$,
$\kappa\ge3$, and centre the critical ball at $n/F(n)$. Then
\[
 \frac{hnF'(n)}{F(n)}=2h+\frac{2h}{tn-1}.
\]
Thus $T_n$ consists exactly of the constants, attaining the loss
$\delta=1$ in the dimension bound. For $F$ with $\ell(F)\ge2$
the affine spaces of Remark~\ref{rem:affine} give
$E\ge(1-1/\ell(F))\kappa-O(1)$ in suitable critical balls.
In particular, for $X^2+1$ in odd characteristic we have
$\gcd(aF'(n),F(n))=1$ at every counted point, yet in these balls
the tangent dimension can be at least $\kappa/2-O(1)$.

\emph{Dependence on the field.}
For $Q_0=N_0=1$ the total number of fractions gives
\[
 D_{tX^k}(1,1)\ge(q-1)^3q^{k-1},\qquad
 D_{(X-t^2)^2}(1,1)\ge q^2(q-1)^2\quad(p\ne2).
\]
The first count uses $n=t+c$ for $c\in\F_q^\times$ and the second
uses $n=1$. For $p\nmid k$ these examples show why the constant for
general exceptional polynomials must be allowed to depend on $q$.
The second also explains the small degrees in Lemma~\ref{lem:trivialFF}.
Here $\rho_1=2$ yet $F(t)$ and $F(t+1)$ have degree $4$, and their
reciprocals differ in absolute value by $q^{-6}$, so lie in one ball
at $N_0=5>2\rho_1$.

\subsection{Sharpness and roots of unity}
The construction of Baier and Singh for squares \cite[Lemma~3.2]{BSsq}
extends to all powers via Proposition~\ref{prop:rational}.

\begin{proposition}\label{prop:rate}
For every monic $G$ of degree $\kappa\ge1$,
\[
 M_{X^k}(\kappa)\ge\#\{w\in A/GA:w^k=1\}.
\]
If $k\mid q-1$ this count equals $k^{\omega(G)}$ and
$M_{X^k}(\kappa)\ge k^{\kappa/(1+\log_q\kappa)-1}$.
\end{proposition}

\begin{proof}
Take $R=G$ and $y=c=1$ in Proposition~\ref{prop:rational}.
For $k\mid q-1$ the $k$ linear factors of $X^k-1$ are pairwise
coprime over $\F_q$. Hence there are exactly $k$ roots modulo each
prime power, and the counts multiply by the Chinese remainder theorem.

Put $d=\max(1,\lceil\log_q\kappa\rceil)$. The squarefree polynomial
$t^{q^d}-t$ has degree at least $\kappa$ and all its prime factors
have degree at most $d$ \cite[Ch.~3]{LN}. Multiply distinct factors
until the next would exceed degree $\kappa$, and complete to degree
$\kappa$ with a power of $t$. This gives $\omega(G)>\kappa/d-1$,
as required.
\end{proof}

\begin{proposition}\label{prop:sharp}
If $k\mid q-1$ and $1\le\kappa\le q$, then $M_{X^k}(\kappa)=k^\kappa$.
\end{proposition}

\begin{proof}
Use $\kappa$ distinct linear factors for $G$ in Proposition~\ref{prop:rate}
and apply Theorem~\ref{thm:bezout}(b).
\end{proof}

\subsection{Hankel matrices and idempotents}\label{sec:hankel}
For squares in odd characteristic the first three authors \cite{BBC}
wrote the equations in the coefficient vector $x$ of $n$ as
\[
 x^{\mathsf T}M_i x=0,\qquad
 M_i=(c_{i+j+l}(\alpha))_{0\le j,l\le\kappa},\qquad 1\le i\le r.
\]
Their approach required the dimension of the whole projective
intersection. Linear independence of the Hankel matrices leaves this
dimension undetermined. For example, take $\alpha=t^{-2\kappa}$ and
$r=\kappa$. The coefficients of $t^\kappa,\ldots,t^{2\kappa-1}$ in
$n^2$ must vanish. In the monic chart, descending from the highest
of these coefficients gives $n=t^\kappa$ since $2\ne0$. At infinity
the condition is simply $2\deg n<\kappa$. Thus the intersection is
\[
 \{[t^\kappa]\}\ \sqcup\ \mathbb P^{\lfloor(\kappa-1)/2\rfloor}
\]
even though the matrices have disjoint nonempty supports.
The extra component contributes no counted points. On the monic chart
the Jacobian has rows $2(M_i x)^{\mathsf T}$ with the last entry
deleted. Proposition~\ref{prop:excbezout} gives rank $r$ at each
counted point from the coprimality of its own numerator and denominator.

At the critical scale $N_0=3\kappa$, fix $\alpha\in\T$ and write
\[
 B(u,v)=(c_i(\alpha uv))_{1\le i\le\kappa},\qquad
 L_n\colon V_\kappa\longrightarrow\F_q^\kappa,\quad u\longmapsto B(n,u).
\]
The following formulation of the equations and their Jacobian is
due to the fourth author \cite{Ly}.

\begin{proposition}[idempotents]\label{prop:idempotents}
A monic $n$ of degree $\kappa$ gives a fraction in the ball exactly
when $B(n,n)=0$, with numerator $a=[\alpha n^2]$. This fraction is
reduced precisely when $L_n$ is invertible. Given one counted point
$n_0$, define a commutative bilinear product on $V_\kappa$ by
\[
 u\star v=L_{n_0}^{-1}B(u,v),\qquad M_\iota u=\iota\star u.
\]
Then $n=n_0-2\iota$ gives a bijection from the idempotents $\iota$
for which $I-2M_\iota$ is invertible to the counted points.
\end{proposition}

\begin{proof}
The ball condition is $|\alpha n^2-a|<q^{-\kappa}$.
Whenever it holds, the differential calculation of
Proposition~\ref{prop:tangent} gives
$\ker L_n=\{u\in V_\kappa:n\mid au\}$, which vanishes exactly when
$\gcd(a,n)=1$. Bilinearity gives
\[
 B(n,n)=4L_{n_0}(\iota\star\iota-\iota),\qquad
 L_n=L_{n_0}(I-2M_\iota),
\]
and $2$ is invertible.
\end{proof}

In general $\star$ need not be associative. When it is, $M_\iota^2=M_\iota$
for each idempotent, so $1/2$ cannot be an eigenvalue and all
idempotents count. For example, let $R$ be monic of degree $\kappa$,
$\alpha=1/R-t^{-3\kappa}$ and $n_0=R+1$. This is a counted point by
Proposition~\ref{prop:rational}. On $V_\kappa$ the correction term
$t^{-3\kappa}$ contributes nothing to $B(u,v)$ or $L_{n_0}(u)$,
and $n_0\equiv1\bmod R$. Thus $B(u,v)=L_{n_0}([uv]_R)$, giving the
usual product in $A/RA$ and the $2^{\omega(R)}$ idempotents of
Examples~\ref{ex:hankel}(i).

\subsection{Mixed powers}\label{sec:mixed}
Write $k=uv$ with $u=p^e>1$, $v>1$ and $p\nmid v$. The derivative
of $X^k$ vanishes. We first separate the powers of $t$ in each
numerator according to their exponents modulo $u$.

\begin{proposition}\label{prop:mixed}
For $\kappa\ge1$ and $r=\lfloor\kappa/u\rfloor$,
\[
 q^{\kappa-r}\le M_{X^k}(\kappa)\le v^r q^{\kappa-r}.
\]
The upper bound is attained if $v\mid q-1$ and $r\le q$.
\end{proposition}

\begin{proof}
The lower bound is Corollary~\ref{cor:pr}. If $r=0$, at most one
numerator is possible for each $n$, giving equality. Suppose $r\ge1$.
In a critical ball write
\[
 a_n=\sum_{j=0}^{u-1}t^j b_{n,j}^{\,u},\qquad
 \frac{a_n}{n^k}=\sum_{j=0}^{u-1}t^j
                   \left(\frac{b_{n,j}}{n^v}\right)^u,
 \qquad b_{n,j}\in V_{v\kappa}.
\]
This decomposition is unique since $\F_q$ is perfect. For each $j$,
the first $v\kappa+r$ coefficients of $b_{n,j}/n^v$ agree for all
counted $n$, since
\begin{equation}\label{eq:mixedagree}
 c_s(b_{n,j}/n^v)^u=c_{us-j}(a_n/n^k),\qquad
 1\le us-j\le(k+1)\kappa\quad(1\le s\le v\kappa+r).
\end{equation}
At every root of $n$ at least one $b_{n,j}$ is nonzero by coprimality.
Choose $\lambda_j\in\overline{\F}_q$ so that
$b_n=\sum_j\lambda_j b_{n,j}$ is prime to every corresponding $n$.
This excludes only finitely many proper hyperplanes in
$\overline{\F}_q^{\,u}$. The fractions $b_n/n^v$ therefore lie in one
ball at scale $v\kappa+r$. Theorem~\ref{thm:bezout}(c), with coefficients
extended as explained after Proposition~\ref{prop:tangent}, gives
the upper bound.

For sharpness, fix a monic $R$ of degree $r$ and take all monic $n$
of degree $\kappa$ with $n^v\equiv1\bmod R$. Put $b=(n^v-1)/R$.
The reduced fractions
\[
 \frac b{n^v}=\frac1R-\frac1{Rn^v}
\]
agree through $v\kappa+r$ coefficients by monicity. Their $u$-th
powers agree through at least $u(v\kappa+r+1)-1\ge(k+1)\kappa$
coefficients. Each root of $X^v-1$ modulo $R$ gives $q^{\kappa-r}$
choices of $n$. When $v\mid q-1$ and $r\le q$, a product of $r$
distinct linear factors gives $v^r$ roots.
\end{proof}

For $v<q$ the upper bound is at most
$(q/v)(q^{1-1/u}v^{1/u})^\kappa$. We return to fixed $q$ in
Section~\ref{sec:mixedfixed}.

\section{The fixed-field bound}\label{sec:fixedq}

\begin{theorem}\label{thm:fixedq}
If $F$ is exceptional and $q$ is fixed, then $M_F(\kappa)=q^{o(\kappa)}$.
\end{theorem}

\subsection{The idea of the proof}\label{sec:fixedqstrategy}
Consider first $F=X^k$, with $p\nmid k$. Translating each fraction by $1$ gives a unit
$x=g/n^k$ at infinity, with $g=n^k+a$ coprime to $n$. Expand
\[
 \cX(z)=\frac{x(t+z)}{x(t)},\qquad
 \cY(z)=\cX(z)^{-1/k}
       =\frac{n(t+z)}{n(t)}
         \left(\frac{g(t+z)}{g(t)}\right)^{-1/k}.
\]
The coefficients of either series are polynomials in those of the other.
At primes dividing $g$, multiplication by $g$ clears the poles of every
coefficient of $\cX$. At every other prime, multiplication by $n$ clears
those of $\cY$. Hence an expression of degree at most $L$ in \emph{each}
system, with coefficients in $A$, has denominator dividing $(gn)^L$.

This gives the critical exponent $(k+1)\kappa$ per factor. If a critical
ball contains exponentially many fractions, we can fix a few more Laurent
coefficients and still retain exponentially many. Differences between
corresponding coefficients of $\cX$ now have size at most
$q^{-(k+1+\eps)\kappa}$. In a polynomial expanded about one member of the
cluster, sufficiently long products of differences can therefore be
discarded without losing the ability to detect a nonzero value.

The issue is to find enough expressions that are short in \emph{both}
systems, while keeping the space of truncated expansions small. We use a
common filtration and vary the weight of a factor. The key estimate is
that the logarithm of a weighted dimension has large negative slope.
We prove this by counting independent derivatives in successive blocks.
For a general exceptional $F$, a second family of derivatives accounts
for the factor in $X^p$.

\subsection{The two expansions}\label{sec:crowd}\label{sec:weights}
By Lemma~\ref{lem:excform} we can write
\begin{equation}\label{eq:excF}
 F=(X-u_0/v_0)^rF_0(X^p),\qquad 1\le r<p,\qquad
 (u_0,v_0)=1,\quad v_0\ \text{monic}.
\end{equation}
Substitute $n=(f+u_0)/v_0$ and clear fixed denominators to obtain
\begin{equation}\label{eq:fPhi}
 f=v_0n-u_0,\qquad
 \mathfrak c F(n)=f^r\Phi_f,\qquad
 \Phi_f=\Phi(f^p),\quad \Phi(Z)=\sum_i\phi_i Z^i\in A[Z],\quad
 0\ne\mathfrak c\in A.
\end{equation}
Also $f\mid F(n)$ by Gauss's lemma applied to $v_0X-u_0$.
For large $\kappa$ we have $\deg f=\kappa+\deg v_0$, and the leading
term of $\Phi$ determines $\deg\Phi_f$. Fix $C$ with
$\deg(\mathfrak c\Phi_f)\le C\kappa$ for all such $\kappa$.

Suppose Theorem~\ref{thm:fixedq} fails. For some $0<\eps<1/5$ and
infinitely many $\kappa$, a critical ball contains at least $q^{5\eps\kappa}$
pairs. Fix the next $\lceil\eps\kappa\rceil$ Laurent coefficients of
the fractions and the first $\lceil\eps\kappa\rceil$ coefficients below
the leading term of $n$. By pigeonholing, at least $q^{\eps\kappa}$ pairs
remain. Each $n$ determines $a$ uniquely. On this set $\mathcal C_\kappa$
of parameters put
\begin{equation}\label{eq:xg}
 g=F(n)+a,\qquad x=\frac{g}{F(n)},\qquad
 (g,F(n))=1,\qquad \deg g=\rho_\kappa.
\end{equation}
Writing $D=k+1+\eps$, we have for any two members
\begin{equation}\label{eq:crowddist}
 |x|=1,\qquad |x-x'|\le q^{-D\kappa},\qquad
 |f-f'|/|f|\le q^{-\eps\kappa}.
\end{equation}

For $y\in K_\infty$ write $\dl_i y$ for the coefficient of $z^i$ in
$y(t+z)$, so $\dl_it^a=\binom ai t^{a-i}$ also for negative $a$.
The substitution is a ring homomorphism, and
\[
 |\dl_i y|\le q^{-i}|y|,\qquad
 \dl_i\dl_j=\binom{i+j}j\dl_{i+j},\qquad
 (y^p)(t+z)=\sum_{j\ge0}(\dl_jy)^p z^{pj}.
\]
Write $S_y=y(t+z)/y(t)$ for $y\ne0$. We use the two rows of generators
\begin{equation}\label{eq:XY}
\begin{array}{ll}
 \cX=S_x=1+\sum_{i\ge1}X_i z^i,&
 S_f^p=1+\sum_{j\ge1}B_j z^{pj},\\[2pt]
 \cY=S_f S_g^{-1/r}=1+\sum_{i\ge1}Y_i z^i,&
 S_g^p=1+\sum_{j\ge1}E_j z^{pj}.
\end{array}
\end{equation}
All roots of series have constant term $1$. Since $p\nmid r$,
the coefficients of an $r$-th root are determined recursively over
$\F_p$ by comparing coefficients. By \eqref{eq:crowddist}, the functions
$X_i=\dl_i x/x$ and $B_j=(\dl_j f/f)^p$ have absolute value at most one, and
\begin{equation}\label{eq:Xclose}
 |X_i-X'_i|\le q^{-D\kappa},\qquad
 |B_j-B'_j|\le q^{-\theta D\kappa},\qquad
 \theta=\min\{1/2,p\eps/D\}.
\end{equation}
Indeed, for $|y|=|y'|\ne0$ the difference of the $i$-th coefficients of
$S_y$ and $S_{y'}$ has size at most $|y-y'|/|y|$ by the ultrametric inequality.

The change of generators follows from
\begin{equation}\label{eq:twosteps}
 \cX\mathcal R=\cY^{-r},\qquad
 S_f^p=\cY^p(S_g^p)^{1/r},\qquad
 \mathcal R=S_{\Phi_f}/S_{\mathfrak c}.
\end{equation}
To express $\mathcal R$ in terms of the $B_j$, adjoin to both rows
the coefficients $\mathsf a_1,\ldots,\mathsf a_m$ of the positive-degree
monomials in $z,T$ in the two polynomials
\begin{equation}\label{eq:aux}
 \frac{\sum_i\phi_i(t+z)f^{pi}(1+T)^i}{\Phi_f}
 \quad\text{and}\quad S_{\mathfrak c}.
\end{equation}
Both constant terms are $1$. The substitution $T=S_f^p-1$ gives $S_{\Phi_f}$ in the first polynomial.
Comparison of degrees and \eqref{eq:aux} give
\begin{equation}\label{eq:auxden}
 |\mathsf a_l|\le1,\qquad \mathfrak c\Phi_f\,\mathsf a_l\in A .
\end{equation}

\begin{lemma}[Denominators]\label{lem:poles}
Suppose a function $v$ has polynomial expressions over $A$ in both
rows of \eqref{eq:XY}, including the $\mathsf a_l$. If every monomial
has at most $L$ factors $X_i$ or $Y_i$, respectively, and at most
$R_0$ copies of each $\mathsf a_l$, then, for integral $R_0\ge0$,
\[
 (gf)^{\lfloor L\rfloor}(\mathfrak c\Phi_f)^{mR_0}v(n)\in A .
\]
\end{lemma}
\begin{proof}
After \eqref{eq:auxden} it suffices to check each prime $\pi$.
For $\pi\mid g$, both $F(n)$ and $f$ are units at $\pi$, so
$g\cX=g(t+z)/S_{F(n)}$ and $S_f^p$ have integral coefficients there.
For $\pi\nmid g$ the same holds for $f\cY=f(t+z)S_g^{-1/r}$ and $S_g^p$.
Applying the corresponding expression for $v$ at each prime proves the claim.
\end{proof}

\subsection{A generic parameter by subsequences}\label{sec:generic}
The coefficients of a relation among the derivatives can vary with
$\kappa$. We need a field that retains such relations. The following
elementary selection argument will also let us pass dimensions back to
finite sets.

\begin{lemma}\label{lem:generic}
Let a countable family of $K$-valued functions on the $\mathcal C_\kappa$
be given, closed under the operators $\dl_i$ acting pointwise.
After passing to a subsequence, there are subsets
$\mathcal S_\kappa\subseteq\mathcal C_\kappa$ with
$\#\mathcal S_\kappa>q^{\eps\kappa/2}$ and fields
$K\subseteq\bK\subseteq\bE$ with the following properties.
\begin{enumerate}[label=\textup{(\roman*)}]
\item Elements of $\bK$ are sequences of scalars in $K$ modulo eventual
equality, and $\bK=\bK^p(t)$. The given functions define elements of
$\bE$. The Hasse derivatives act on both fields and $t\notin\bE^p$.
\item Each fixed finite list of monomials in the functions has rank
over $\bK$ in $\bE$ equal to its eventual rank over $K$ on
$\mathcal S_\kappa$.
\item A polynomial in the functions over $\bK$ which is zero in $\bE$
vanishes on all of $\mathcal S_\kappa$ for large $\kappa$. A nonzero
one is nonzero on more than half of $\mathcal S_\kappa$ for large $\kappa$.
\end{enumerate}
\end{lemma}

\begin{proof}
Enumerate the finite lists of monomials. For the first list, pass to
an infinite subsequence and replace the sets by subsets retaining a
fixed positive proportion, chosen so that the rank is constant and as
small as possible. This is possible since ranks take finitely many values.
For each fixed $c>0$, eventually every subset of relative size at least
$c$ has this same rank, by minimality. Repeat for the successive lists.
At every finite stage this property persists for the earlier lists,
since the product of finitely many retained proportions is positive.

At stage $j$ choose one degree larger than all previously chosen ones,
large enough that the current set has size $>q^{\eps\kappa/2}$ and that
the first $j$ ranks persist on every subset of at least half its size.
Call this set $\mathcal S_\kappa$. Along this diagonal sequence, for
each fixed list the rank is eventually constant and the relation space
is unchanged on restriction to any such subset.

For each list take the entries of the reduced row echelon basis of
its space of relations over $K$, as sequences in $\kappa$ (ignore
finitely many initial terms). Together with the constant sequences
from $K$, close these countably many sequences under arithmetic,
inversion with $0^{-1}$ temporarily set to $0$, the $\dl_i$, and the
coordinate maps $y\mapsto y_i$ in the unique expansion
$y=\sum_{i<p}t^i y_i^p$ in $K$. This still gives a countable set.
A further diagonal subsequence makes each sequence eventually zero or
eventually everywhere nonzero. Modulo eventual equality these sequences
form a field $\bK$ with $\bK=\bK^p(t)$.

In the ring of sequences of functions on $\mathcal S_\kappa$ modulo
eventual equality, take the $\bK$-algebra generated by the given functions.
The echelon bases give precisely the relations over $\bK$. Indeed, their
pivot positions stabilise, and reduction of any coefficient vector over
$\bK$ leaves a vector which is either eventually zero or eventually
nonzero. In the latter case the corresponding function cannot vanish on
half the set, by the rank property. This proves (ii) and (iii), and
also shows that the algebra is a domain, since two sets of relative
size greater than $1/2$ intersect. Take $\bE$ to be its fraction field.
The Taylor homomorphism extends to fractions by division of series,
and $\dl_1t=1$ excludes $t\in\bE^p$.
\end{proof}

Apply the lemma to the family generated by $x,f$ and the functions in \eqref{eq:XY} and
\eqref{eq:aux} under all Hasse derivatives. Use the same symbols
for their images in $\bE$. All subsequent limits in $\kappa$ are
along this subsequence.

\subsection{How many derivatives are independent?}\label{sec:density}
Give $\dl_i x$ index $i$ and $\dl_{pj}(f^p)=(\dl_j f)^p$ index $pj$,
including index zero in both lists. Write $d_s$ for the transcendence
degree over $\bK$ of the entries of index $<s$. For $P=p^a$, $a\ge1$,
put $m_P=d_P$. Split the lists into blocks of indices
$[\beta P,(\beta+1)P)$, each with $P+P/p$ entries. Let $Z=(Z_\nu)$ be the first block and $Z_\nu^{(\beta)}$ the
entry at position $\nu$ in block $\beta$.

\begin{lemma}\label{lem:density}
For every $P$ we have $m_P\ge\eps P/(2p)$.
\end{lemma}
\begin{proof}
Put $P'=P/p$. Grouping the exponents of $f$ modulo $P'$ gives
$f=\sum_{i<P'}t^iy_i^{P'}$, with $y_i\in A$ of degree at most
$(\kappa+\deg v_0)/P'$. For $j<P'$,
\[
 (\dl_jf)^p=\sum_{i=j}^{P'-1}\binom ij t^{p(i-j)}y_i^P .
\]
Thus the coordinates $y_i^P$ are linear combinations of the first block
over $K$, by triangularity. Choose a transcendence basis of size $d\le m_P$
over $\bK$ among these coordinates in $\bE$. Each remaining coordinate satisfies
a polynomial equation over the chosen ones with nonzero leading
coefficient, after clearing denominators. By Lemma~\ref{lem:generic}
all the equations hold on $\mathcal S_\kappa$ and the product of their
leading coefficients is nonzero on more than half the set for large
$\kappa$. There each choice of the $d$ coordinates leaves at most a
fixed number of possibilities for the rest, bounded by the product of
the degrees of the equations. The coordinates determine $n$, and each has at most
$q^{1+(\kappa+\deg v_0)/P'}$ possible values. Hence
\[
 \tfrac12q^{\eps\kappa/2}
 \ll_P q^{d(1+(\kappa+\deg v_0)/P')},
\]
where the constant may also depend on the chosen equations. Let
$\kappa\to\infty$ to obtain $m_P\ge d\ge\eps P' /2$.
\end{proof}

\begin{lemma}[Propagation of relations]\label{lem:propagation}\label{sec:propagation}
There is a set $I$ of $m_P$ positions such that for $\beta\ge1$ and
$\nu\notin I$,
\begin{equation}\label{eq:propagation}
 A_\nu(Z)Z_\nu^{(\beta)}=R_{\beta\nu},\qquad A_\nu(Z)\ne0.
\end{equation}
Here $R_{\beta\nu}$ is a polynomial over $\bK$ in earlier blocks and
the entries of block $\beta$ at positions in $I$. Every monomial in
this relation has at most $C_P$ factors of total index at most
$\beta P+C_P$, with $C_P$ independent of $\beta$.
\end{lemma}
\begin{proof}
Put $\bL=\bK(Z)$. We have $[\bL:\bL^p]=p^{1+m_P}$.
Indeed $[\bK:\bK^p]=p$, adjoining one transcendental element multiplies
this degree by $p$, and a finite extension leaves it unchanged by the
tower law. Since $t\notin\bE^p$ and $\bK=\bK^p(t)$, it follows that
$[\bL:\bL^p\bK]=p^{m_P}$. Adjoin the $Z_\nu$ successively to
$\bL^p\bK=\bK(Z^p)$, retaining the positions $I$ where the degree
increases. Each increase is by $p$. Thus $|I|=m_P$ and the products
$Z_I^\gamma$ with all exponents $<p$ form a basis. Clearing denominators
gives, for $\nu\notin I$,
\[
 A_\nu(Z)Z_\nu=\sum_\gamma C_{\nu\gamma}(Z)Z_I^\gamma,\qquad
 A_\nu,C_{\nu\gamma}\in\bK[Z^p],\quad A_\nu(Z)\ne0 .
\]

Apply $\dl_{\beta P}$ to this identity. For $0\le i<P$ and $y=x,f^p$,
\[
 \dl_{\beta P}\dl_i y=\dl_{\beta P+i}y,\qquad
 \dl_b\dl_i y=0\quad\text{if }b<\beta P\le b+i .
\]
Indeed $\binom{b+i}i$ modulo $p$ equals $\binom{(b+i)\bmod P}i$
by $(1+T)^P=1+T^P$. The upper index on the right is $i$ for
$b=\beta P$ and less than $i$ in the second case.
Only a full derivative on one factor can therefore reach block $\beta$.
As the formal partial derivatives of $A_\nu,C_{\nu\gamma}$ vanish,
the only new entry outside $I$ is the one in \eqref{eq:propagation}.
The product rule adds at most $\beta P$ to the total index, preserves
the bound on the number of factors, and keeps scalars in $\bK$.
\end{proof}

Put $\lambda=\inf_P m_P/P>0$. Each further block adds at most $m_P$
to the transcendence degree by Lemma~\ref{lem:propagation}. For fixed
$P$ and $s\ge P$, let $P_1$ be the least power of $p$ at least $s$.
Counting blocks before $s$ and then between $s$ and $P_1$ gives
\[
 \lambda P_1-\bigl((P_1-s)/P+2\bigr)m_P
 \le d_s\le (s/P+1)m_P .
\]
As $P_1\le ps$, taking $m_P/P$ arbitrarily close to $\lambda$ proves
$d_s/s\to\lambda$. Normalising the two lists to $X_i,B_j$ and dropping
index zero changes $d_s$ by at most two, since adjoining $x,f^p$ recovers
the original lists. Selecting successive transcendental entries in
increasing index order therefore gives an algebraically independent
set $\mathcal D$ among the $X_i,B_j$ with
\begin{equation}\label{eq:independent}
 \#\{z\in\mathcal D:\operatorname{index}(z)<s\}=\lambda s+o(s).
\end{equation}

\subsection{A common filtration}\label{sec:filtration}
Fix a power $M$ of $p$ and use only indices $<M$ in \eqref{eq:XY}.
Let $0\le b\le b_*:=1/32$. For now take $w(u)=w_0(u):=u+u^2$ on
$[0,1]$. We will also use increasing convex $w$ with $w(0)=0$ and
$w(u)\ge u$. Assign weights
\begin{equation}\label{eq:weights}
\begin{array}{cccc}
 \toprule
 \text{Generators}&\text{Index}&\text{Weight}&\text{Length}\\ \midrule
 X_i,\ Y_i&i&W_i=Mw(i/M)-1/2+b&1\\
 B_j,\ E_j&pj&W'_j=Mw(pj/M)-3/4+\theta b&\theta\\
 \mathsf a_l&0&\tau=1/16&0\\
 \bottomrule
\end{array}
\end{equation}
Weights and lengths add under multiplication. Write $W_b(\mathfrak m)$
and $|\mathfrak m|$ for the weight and length of a monomial. Changing
$b$ by $\zeta$ adds $\zeta|\mathfrak m|$ to its weight.

\begin{lemma}\label{lem:filtration}
The monomials of weight at most $s$ in either row, with the auxiliary
coefficients, have the same span over $\F_p$. This holds also after
adjoining $t$ with any common positive weight.
\end{lemma}
\begin{proof}
Convexity and $w(0)=0$ give $w(u+v)\ge w(u)+w(v)$ for $u+v\le1$.
Both sequences of weights are therefore superadditive, and
\[
 W_i\ge i/4,\qquad W'_j\ge pj/4,\qquad
 pW_j\le W'_j,\qquad W'_j+\tau\le W_{pj}.
\]
For the third inequality use $p(-1/2+b)\le-3/4+\theta b$, even for $p=2$.
In products, inverses and $r$-th roots of series with constant term one,
the input indices of each monomial sum to the output index. Hence a
bound $W_i$ for the weight of the coefficient of $z^i$ is preserved.

First keep the $B_j$ fixed. By \eqref{eq:aux}, a coefficient of
$S_{\Phi_f}$ of positive index $i$ consists of terms with at most one
$\mathsf a_l$ times a product of $B_j$ of total index at most $i$.
The last weight inequality bounds each term by $W_i$. The same bound
holds for $S_{\mathfrak c}$, so the first identity of
\eqref{eq:twosteps} exchanges $\cX$ and $\cY$ without increasing weight.
Next keep the $Y_i$ fixed and use the second identity in the variable
$z^p$. The bound $pW_j\le W'_j$ for $Y_j^p$ allows the exchange of
$B_j$ and $E_j$ in both directions. These substitutions fix $t$.
\end{proof}

For a filtered algebra generated by finitely many elements with positive
weights, let $H(s)$ be the dimension of the span of monomials of weight
at most $s$, zero for $s<0$. Set
\begin{equation}\label{eq:Zdef}
 Z(c)=\int_0^\infty H(s)e^{-cs/M}\,\frac{c\,ds}{M}
     =\sum_{\mathfrak m\in\cB} e^{-cW_b(\mathfrak m)/M}\qquad(c>0).
\end{equation}
Here $\cB$ is obtained by scanning monomials in increasing weight,
breaking ties lexicographically, and retaining each monomial independent
of the preceding ones. This gives a basis at every level, proving the
identity by integration. Any independent collection gives a lower
bound for $Z(c)$, and all formal monomials give the finite upper bound
$\prod_{\omega}(1-e^{-c\omega/M})^{-1}$ over the generator weights.
Every divisor of a retained monomial is retained, since one can multiply
a dependence on earlier monomials by any fixed monomial.

\subsection{Growth of the filtered spaces}\label{sec:growth}
Let $Z_{\bK}(c)$ denote \eqref{eq:Zdef} for the first row and the
auxiliary coefficients in $\bE$ over $\bK$. Put
\[
 \gamma(v)=-\log(1-e^{-v}),\qquad I_c(w)=\int_0^1\gamma(cw(u))\,du .
\]

\begin{proposition}\label{prop:growth}
For fixed $b,c$ and smooth $w$ as above,
$\displaystyle\lim_{M\to\infty} M^{-1}\log Z_{\bK}(c)=\lambda I_c(w)$
through powers of $p$.
\end{proposition}
\begin{proof}
A free generator of weight $\omega$ contributes $\gamma(c\omega/M)$
to the logarithm. For a list with $\delta s+o(s)$ entries of index
$<s$ and bounded multiplicities, the sum of these contributions over
indices $1\le i<M$, divided by $M$, tends to $\delta I_c(w)$ when
$\omega=Mw(i/M)+O(1)$ and $\omega\ge i/4$.
This follows by Riemann summation away from zero and domination near
zero by $\gamma(cu/4)$, a decreasing integrable function. Applying
this to the free family in \eqref{eq:independent} gives the lower bound.

For the upper bound we record the effect of one relation. Suppose we
adjoin $z$ of weight $\omega$ to an already filtered domain $B\subset\bE$.
The polynomial ring $B[T]$ with $T$ of weight $\omega$ has weighted
dimension $Z_B(c)/(1-e^{-c\omega/M})$, by summing over the powers of $T$.
If a nonzero polynomial of weight at most $\Omega$ vanishes at $z$,
multiplication by that polynomial embeds the piece of level $s-\Omega$
into the kernel of evaluation at level $s$. Integrating the dimension
inequality gives
\begin{equation}\label{eq:onefactor}
 Z_{B[z]}(c)\le
 \frac{1-e^{-c\Omega/M}}{1-e^{-c\omega/M}}Z_B(c).
\end{equation}

Fix $P$ and take $M>P$. Enlarge the generators by $x,f^p$ of weight one.
Adjoin these and the auxiliary coefficients first, then the normalised
derivatives block by block, putting the positions in $I$ first within
each block. In \eqref{eq:propagation} replace the original entries
by $xX_i$ and $f^pB_j$, taking $X_0=B_0=1$. For $1\le\beta<M/P$
and $\nu\notin I$ we obtain a polynomial linear in the new generator
with nonzero leading coefficient in the preceding domain. Its weight
is at most
\[
 \Omega_\beta=Mw(\beta P/M)+O_{P,w}(1).
\]
Indeed, extend $w$ linearly past $1$ with slope $w'(1)$. The index
and factor bounds in Lemma~\ref{lem:propagation} give weight at most
$Mw((\beta P+C_P)/M)+C_P$ by superadditivity. The mean value theorem
allows a fixed positive additive constant in $\Omega_\beta$.

The free bound for all generators, with the saving in
\eqref{eq:onefactor} at each of these steps, gives
\[
\begin{split}
 \log Z_{\bK}(c)\le{}&
 \sum_{1\le i<M}\gamma(cW_i/M)+\sum_{1\le j<M/p}\gamma(cW'_j/M)
 +O_{F,c}(\log M)\\
 &-(P+P/p-m_P)\sum_{1\le\beta<M/P}\gamma(c\Omega_\beta/M).
\end{split}
\]
Enlarging the list can only increase the filtered dimensions. The three
sums have densities $1,1/p,1/P$, respectively. Thus the upper limit
after division by $M$ is at most $(m_P/P)I_c(w)$. Take the infimum
over $P$.
\end{proof}

\subsection{From the generic parameter to the finite sets}\label{sec:specialisation}\label{sec:constants}
On $\mathcal S_\kappa$ let $H^0_\kappa(s)$ denote the dimension over
$K$ for the same generators, and $Z^0_\kappa(c)$ its integral
\eqref{eq:Zdef}. For fixed $M,w,b,c$,
\begin{equation}\label{eq:special}
 Z^0_\kappa(c)\longrightarrow Z_{\bK}(c).
\end{equation}
Indeed, the list at every fixed level is finite. Its rank stabilises by
Lemma~\ref{lem:generic}, and the free bound in \eqref{eq:Zdef} gives
an integrable majorant.

The conditions on Laurent coefficients will be linear over $\F_q$.
Accordingly, adjoin $t$ with weight $1/\kappa$ and length zero, and take
\[
 \mathcal V(s)=\operatorname{span}_{\F_q}
 \{t^\mu\mathfrak m:\mu\ge0,\ \mu/\kappa+W_b(\mathfrak m)\le s\},
 \qquad H_\kappa(s)=\dim_{\F_q}\mathcal V(s).
\]
Here and below $\mu$ is an integer. The space is the same for either
row by Lemma~\ref{lem:filtration}. Denote its integral at $c=1$ by
$Z_\kappa(w,b)$.

\begin{lemma}\label{lem:constants}
For fixed $w,b$ and $0<c<1$ we have
\begin{equation}\label{eq:Zlower}
 M Z^0_\kappa(1)\le Z_\kappa(w,b)/\kappa\ll_{F,c} M Z^0_\kappa(c).
\end{equation}
In particular, taking $\kappa$ large after $M$,
\begin{equation}\label{eq:constantlimit}
 \lim_{M\to\infty}\limsup_{\kappa\to\infty}
 \left|\frac1M\log\frac{Z_\kappa(w,b)}{\kappa}-\lambda I_1(w)\right|=0 .
\end{equation}
\end{lemma}
\begin{proof}
All nonnegative powers of $t$ times a $K$-independent family are
independent over $\F_q$. Applying this to the basis in \eqref{eq:Zdef}
gives a factor $(1-e^{-1/(\kappa M)})^{-1}\ge\kappa M$.

For the reverse bound, values at $H^0_\kappa(s)$ suitably chosen
parameters determine every function in $\mathcal V(s)$ by linear
algebra over $K$. At any one parameter, put
$D_n=gF(n)f\mathfrak c\Phi_f$. Then
$(gF(n))^iX_i\in A$ by expansion of $S_g/S_{F(n)}$,
$f^p B_j\in A$, and \eqref{eq:auxden} holds. A monomial of weight at
most $s$ has total index at most $4s$ and at most $16s$ auxiliary
factors. Thus $D_n^{\lfloor16s\rfloor}$ clears every denominator there.
Since $\deg D_n\ll_F\kappa$ and $|t^\mu\mathfrak m(n)|\le q^{\kappa s}$,
each value uses $O_F(1+\kappa s)$ scalar coefficients. This gives
$H_\kappa(s)\ll_F(1+\kappa s)H^0_\kappa(s)$.
Integrate using $(1+\kappa s)e^{-(1-c)s/M}\ll_c\kappa M$.
Now apply \eqref{eq:special} and Proposition~\ref{prop:growth} and
let $c\uparrow1$, since $I_c(w)\to I_1(w)$.
\end{proof}

\subsection{Choosing the lengths}\label{sec:slopes}\label{sec:window}
Work with $w_0(u)=u+u^2$ and put $\Psi(b)=\log Z_\kappa(w_0,b)$.
The independent derivatives of small index force the slopes
of $\Psi$ to become arbitrarily negative.

\begin{lemma}\label{lem:slopes}
Given $A_*>0$, all secant slopes of $\Psi$ on $[0,b_*]$ are at most
$-A_*$ for all sufficiently large $M$ and then all sufficiently large
$\kappa$ depending on $M$.
\end{lemma}
\begin{proof}
Use the first row alone to define $\Psi$ for all $b\ge0$. By
\eqref{eq:Zdef}, it is the supremum over finite independent families
of the logarithms of sums of exponentials of affine functions of $b$.
Hence it is convex by H\"older's inequality. For $h>0$ put
\[
 w_h(u)=w_0(u)+h\frac{u}{u+\sqrt h}.
\]
This is increasing and convex since
$w_h''(u)=2-2h^{3/2}/(u+\sqrt h)^3\ge0$.
Changing $w_0$ to $w_h$ increases each weight by at most $Mh$,
whereas changing $b_*$ to $b_*+Mh/\theta$ increases the weight of
each $X_i,B_j$ by at least that much. Neither change affects $t$ or
the auxiliary coefficients. By convexity, every secant slope on
$[0,b_*]$ is at most
\[
 \frac{\Psi(b_*+Mh/\theta)-\Psi(b_*)}{Mh/\theta}
 \le\frac{\theta}{Mh}
 \log\frac{Z_\kappa(w_h,b_*)}{Z_\kappa(w_0,b_*)}.
\]
For fixed $h$, \eqref{eq:constantlimit} makes the last expression
arbitrarily close to $\theta\lambda(I_1(w_h)-I_1(w_0))/h$.
For $u>0$,
\[
 \frac{\gamma(w_0(u))-\gamma(w_h(u))}{h}
 \longrightarrow \frac1{e^{w_0(u)}-1}\quad(h\downarrow0).
\]
The quotients are nonnegative and the limit is asymptotic to $1/u$
at zero. Fatou's lemma and $\theta\lambda>0$ give the result by
choosing $h$ small before $M$ and $\kappa$.
\end{proof}

Fix $0<\eta<1/10$ so small that
\begin{equation}\label{eq:etachoice}
 D(1-\eta)-\eta >
 B_*:=(k+1+\eta)(1+2\eta)+mC\eta.
\end{equation}
This is possible since $D=k+1+\eps$. We need two nearby shifts at
which the change in weighted dimension is nearly the same on both sides.

\begin{lemma}\label{lem:window}
Given $\Theta_0>0$, for all sufficiently large $M$ and then all
sufficiently large $\kappa$, there exist $b$ and $\Theta\ge\Theta_0$
such that, with $\zeta=\Theta^{-1/2}$, we have $b\pm\zeta\in[0,b_*]$ and
\begin{equation}\label{eq:window}
 \Psi(b-\zeta)-\Psi(b)\le(1+\eta)\sqrt\Theta,\qquad
 \Psi(b+\zeta)-\Psi(b)\le-\sqrt\Theta .
\end{equation}
\end{lemma}
\begin{proof}
Let $\delta=\eta/4$ and $C_0=(1+\delta)/\delta^2$.
Maximise $\Psi(b)-C_0/b$ on $0<b\le b_*$. A maximum exists by
continuity away from zero and $\Psi(b)\le\Psi(0)$. Comparing with $b/2$
and applying Lemma~\ref{lem:slopes} gives
$A_*b/2\le C_0/b$. Hence $b$ can be forced arbitrarily close to zero.
Set $\zeta=\delta b$, $\Theta=\zeta^{-2}$. Maximality bounds the two
differences by
\[
 \frac{C_0\zeta}{b(b-\zeta)}
 =\frac{1+\delta}{1-\delta}\sqrt\Theta,\qquad
 -\frac{C_0\zeta}{b(b+\zeta)}=-\sqrt\Theta,
\]
respectively. Now $(1+\delta)/(1-\delta)\le1+\eta$.
\end{proof}

\subsection{Two dimension estimates}\label{sec:contradiction}
Fix the parameters of Lemma~\ref{lem:window} and abbreviate
$Z=Z_\kappa(w_0,b)$. Put
\[
 \begin{gathered}
 L=(1+2\eta)M\Theta,\qquad L_0=(1-\eta)M\Theta,\qquad
 T=\lfloor\eta\kappa M\Theta\rfloor,\\
 R_0=\lfloor\eta M\Theta\rfloor,\qquad R=\lfloor B_*\kappa M\Theta\rfloor .
 \end{gathered}
\]
For each row restrict the spanning monomials $t^\mu\mathfrak m$ of
$\mathcal V(s)$ by requiring
\begin{equation}\label{eq:short}
 |\mathfrak m|\le L,\qquad \mu\le T,\qquad
 \text{each exponent of an }\mathsf a_l\text{ is at most }R_0 .
\end{equation}
Denote these spans by $V_X(s)$ and $V_Y(s)$, and put
$J_s=V_X(s)\cap V_Y(s)$. For a function $H$ of the level $s$, write
$\langle H\rangle=\int_0^\infty H(s)e^{-s/M}\,ds/M$.

\begin{lemma}\label{lem:both}
As $\Theta$ grows, $\langle\dim_{\F_q}J_s\rangle\ge(1-o(1))Z$.
\end{lemma}
\begin{proof}
Use the basis of \eqref{eq:Zdef} over $\F_q$ for the first row.
Its elements of length $>L$ remain independent at $b-\zeta$, where
their weights decrease by more than $\zeta L$. Thus their contribution
at $b$ is bounded by
\[
 e^{-\zeta L/M}Z_\kappa(w_0,b-\zeta)\le e^{-\eta\sqrt\Theta}Z
\]
by \eqref{eq:window}. Division by $t^{T+1}$ sends the basis elements
with $\mu>T$ injectively into the same basis by the divisor property.
Their contribution is at most $e^{-(T+1)/(\kappa M)}Z\le e^{-\eta\Theta}Z$.
Likewise the contribution for each excessive auxiliary exponent is
at most $e^{-\tau\eta\Theta}Z$. The same estimates hold for the second
row because the full filtration agrees for both shifts. At each level
the codimension of $J_s$ is at most the sum of the two codimensions.
Integrating bounds the loss by
$2(e^{-\eta\sqrt\Theta}+e^{-\eta\Theta}+me^{-\tau\eta\Theta})Z$.
\end{proof}

\begin{proof}[Proof of Theorem~\ref{thm:fixedq}]
We prove the opposite estimate by truncating the expansion in the first
row. At every parameter $n$, Lemma~\ref{lem:poles} and
$\deg(gf)\le(k+1+\eta)\kappa$ for large $\kappa$ give
\begin{equation}\label{eq:separation}
 v\in J_s\quad\Longrightarrow\quad
 v(n)=0\quad\text{or}\quad |v(n)|\ge q^{-R}.
\end{equation}
Indeed the common denominator there has degree at most
$(k+1+\eta)\kappa L+mC\kappa R_0\le B_*\kappa M\Theta$.

Fix $n_*\in\mathcal S_\kappa$ and write
$\Delta_i=X_i-X_i(n_*)$, $\Gamma_j=B_j-B_j(n_*)$.
For a basis of $J_s$ choose expressions satisfying \eqref{eq:short}
in the first row and extend the choices linearly over $\F_q$.
Expand about $n_*$, leaving $t$ and the $\mathsf a_l$ unchanged.
Retain only terms whose product of differences has length $<L_0$,
giving a linear map $v\mapsto v_{<L_0}$.
With $\|\cdot\|$ the maximum norm on $\mathcal S_\kappa$,
\begin{equation}\label{eq:truncation}
 \|v_{<L_0}\|\le q^T,\qquad
 \|v-v_{<L_0}\|\le q^{T-D\kappa L_0}<q^{-R}
\end{equation}
by \eqref{eq:Xclose}, \eqref{eq:auxden} and \eqref{eq:etachoice}.

The truncated functions lie in the $K$-span $\mathcal T_s$ of
first-row monomials of weight $\le s$ and length $<L_0$, including
the auxiliary factors. Indeed, expanding the differences back into
the original generators only removes factors, with powers of $t$
absorbed into $K$. Let $r(s)=\dim_K\mathcal T_s$. Values at $r(s)$
points suffice to determine the norm of every member of $\mathcal T_s$.
To see this, form the evaluation matrix of a basis and choose a maximal
minor of largest absolute value. By Cramer's rule every column is a
linear combination of the chosen columns with coefficients of absolute
value at most one.

Record at those points the coefficients of $v_{<L_0}$ from $t^T$
through $t^{-R}$. If they all vanish, \eqref{eq:truncation} and
the norm property give $\|v\|<q^{-R}$, so \eqref{eq:separation}
gives $v=0$. We have proved
\[
 \dim_{\F_q}J_s\le (T+R+1)r(s)\ll_F\kappa M\Theta\,r(s).
\]
Every monomial spanning $\mathcal T_s$ has weight at most
$s+\zeta L_0$ at the shift $b+\zeta$. Integrating, translating the
variable by $\zeta L_0$ and applying \eqref{eq:Zlower} at this new shift,
we obtain
\[
 \begin{aligned}
 \langle\dim_{\F_q}J_s\rangle
 &\ll_F\kappa M\Theta\, e^{\zeta L_0/M} Z^0_\kappa(1\,;b+\zeta)\\
 &\le \Theta e^{\zeta L_0/M}Z_\kappa(w_0,b+\zeta)
 \le \Theta e^{-\eta\sqrt\Theta}Z .
 \end{aligned}
\]
Here $Z^0_\kappa(1\,;b+\zeta)$ denotes the integral at the indicated shift,
and the last step uses \eqref{eq:window}. Since $Z>0$ and
$\Theta$ can be arbitrarily large, this contradicts Lemma~\ref{lem:both}.
\end{proof}

\begin{proof}[Proof of Theorem~\ref{main:criterion}]
Corollary~\ref{cor:criticalFF} gives \textup{(i)}$\Leftrightarrow$\textup{(ii)}.
Theorem~\ref{thm:fixedq} gives \textup{(iii)}$\Rightarrow$\textup{(i)},
and Theorem~\ref{main:size} excludes \textup{(i)} for every
nonexceptional polynomial.
\end{proof}

\begin{remark}\label{rem:whypowers}
For a general modulus one could take $\cY=\cX^{-1}=S_{F(n)}/S_g$.
Clearing denominators would then cost $\deg(gF(n))=2k\kappa+O(1)$
per factor, too much for \eqref{eq:etachoice}. The factorisation
\eqref{eq:fPhi} reduces this cost to $\deg(gf)=(k+1)\kappa+O(1)$.
The finitely many auxiliary coefficients account for the remaining
term $mC\eta$ in that inequality.
\end{remark}

\section{Quadratic moduli}\label{sec:quadFF}

Suppose $p$ is odd and write
\[
 F=c_2X^2+c_1X+c_0,\qquad c_2\ne0,\qquad \Delta_F=c_1^2-4c_2c_0.
\]
Following \cite{BCLZ}, we approximate the centre $\alpha$ by $b/s$ and
group the fractions by $m=as-bF(n)$. A less accurate approximation
allows more values of $m$ but confines the parameters $n$ for each
$m$ to a smaller ball. We keep track of both sizes at once.

\begin{lemma}\label{lem:sqrtFF}
For monic $s\in A$ and $h\in A$, put $G=\gcd(h,s)$.
In any open ball of radius $U\in q^{\Z}$, the number of $y\in A$ satisfying
$y^2\equiv h\pmod s$ is at most
\[
 2^{\omega(s)}\left(1+\frac{U|G|^{1/2}}{|s|}\right).
\]
\end{lemma}
\begin{proof}
For each $\pi^\nu\Vert s$, let $v=v_\pi(G)$.
If $v=\nu$, the roots are multiples of $\pi^{\lceil\nu/2\rceil}$.
Otherwise a root must have valuation $v/2$. After dividing the root
by $\pi^{v/2}$ we obtain a unit square root modulo $\pi^{\nu-v}$,
unique up to sign by factoring a difference of squares in odd characteristic.
Thus in either case there are at most two classes modulo
$\pi^{\nu-\lfloor v/2\rfloor}$.
The Chinese remainder theorem gives at most $2^{\omega(s)}$ classes
modulo a polynomial of norm at least $|s|/|G|^{1/2}$.
A class modulo $d$ contributes at most $\max(1,U/|d|)$ points since
$U/|d|$ is an integral power of $q$.
\end{proof}

\begin{proposition}\label{prop:upperFF}
For each $\alpha$ there is a monic $s$ with $|s|\le\sqrt N$ such that
for every $\kappa\ge\kappa_0(F)$,
\[
 P_\kappa(\alpha)\ll_{F,q}1+
  2^{\omega(s)}\tau(s)\left(\frac{q^{3\kappa}}N+
                            \frac{q^{2\kappa}}{\sqrt N}\right).
\]
\end{proposition}
\begin{proof}
Put $T=\lfloor N_0/2\rfloor$. Requiring the coefficients of
$t^{-1},\ldots,t^{-T}$ in $s\alpha$ to vanish imposes $T$ homogeneous
linear conditions on $s\in V_{T+1}$.
Take a nonzero solution and put $b=[s\alpha]$. Reducing $b/s$ and
making $s$ monic gives
\[
 |s|\le q^T,\qquad |s\alpha-b|\le q^{-T-1}.
\]
Write $\rho=\rho_\kappa$ and set
\[
 R=\max\{|s\alpha-b|,|s|/N\}\le N^{-1/2},\qquad
 M=q^\rho R,\qquad W=\frac{q^\kappa|s|}{NR}\le q^\kappa.
\]
Each counted pair $(n,a)$ determines $m=as-bF(n)$, with
\begin{equation}\label{eq:encFF}
 |m-(s\alpha-b)F(n)|<|s|q^\rho/N,\qquad |m|\le M .
\end{equation}
The pair $(n,m)$ determines $a$. If $m=0$, reducedness forces
$F(n)$ to be associate to $s$, giving at most two choices since its
leading coefficient is fixed. We may thus assume $M\ge1$ and count
only $m\ne0$.

For $n,n'$ giving the same $m$, subtracting in \eqref{eq:encFF}
and using $|F(n)-F(n')|<q^\rho$ gives
\[
 R|F(n)-F(n')|<|s|q^\rho/N.
\]
Since $n,n'$ are monic and $p$ is odd,
\[
 |F(n)-F(n')|=|n-n'|\,|c_2(n+n')+c_1|
             =q^{\rho-\kappa}|n-n'|.
\]
Hence $|n-n'|<W$. Moreover, if $b\bar b\equiv1\pmod s$, then
\[
 y=2c_2n+c_1,\qquad
 y^2=4c_2F(n)+\Delta_F\equiv h_m:=\Delta_F-4c_2\bar b m\pmod s.
\]
Applying Lemma~\ref{lem:sqrtFF} in a ball of radius $|c_2|W$ bounds
the number of $n$ for this $m$ by
\[
 2^{\omega(s)}\left(1+\frac{|c_2|W}{|s|}\,|\gcd(h_m,s)|^{1/2}\right).
\]

For each monic $d\mid s$, the condition $d\mid h_m$ confines $m$
to at most one class modulo $d/\gcd(d,c_2)$. This leaves
$O_{F,q}(1+M/|d|)$ possibilities with $|m|\le M$.
Summing over divisors of $\gcd(h_m,s)$ gives
\begin{equation}\label{eq:divsumFF}
 \sum_{|m|\le M}|\gcd(h_m,s)|^{1/2}
 \ll_{F,q}\sum_{d\mid s}|d|^{1/2}\left(1+\frac{M}{|d|}\right)
 \le\tau(s)(|s|^{1/2}+M).
\end{equation}
Summing the bound for $n$ gives
\[
 P_\kappa(\alpha)\ll_{F,q}1+2^{\omega(s)}\tau(s)
 \left(M+\frac{MW}{|s|}+\frac{W}{|s|^{1/2}}\right).
\]
The first term in parentheses is at most $q^\rho/\sqrt N$.
For the others, $M\ge1$ and $W\le q^\kappa$ give
\[
 \frac{MW}{|s|}=\frac{q^{\rho+\kappa}}{N},\qquad
 \frac{W^2}{|s|}\le q^\kappa\frac{MW}{|s|}
                   =\frac{q^{\rho+2\kappa}}{N}.
\]
The claim follows from $q^\rho=|c_2|q^{2\kappa}$.
\end{proof}

The term $W/|s|^{1/2}$ reflects the possible contribution of $d=s$
in \eqref{eq:divsumFF}. If $s$ is a square and $s\mid h_m$, every
multiple of $\sqrt s$ solves the congruence for $y$. If $s$ is squarefree and $s\mid h_m$, one needs $s\mid y$. This explains the square denominators in the
construction of Theorem~\ref{thm:lowerFF} for $\ell=2$.

\begin{proof}[Proof of Theorem~\ref{main:quad}]
The degrees $\kappa<\kappa_0(F)$ contribute $O_{F,q}(1)$ fractions.
For larger degrees with $N_0>2\rho_\kappa$ use
$P_\kappa(\alpha)\le2$ from Lemma~\ref{lem:trivialFF}.
Otherwise $|s|\le\sqrt N\le |c_2|Q^2$, so
$2^{\omega(s)}\tau(s)\ll_{F,q,\eps}Q^\eps$ by Lemma~\ref{lem:div}.
Summing Proposition~\ref{prop:upperFF} geometrically yields
\[
 P(\alpha)\ll_{F,q,\eps}1+Q_0+
 Q^\eps\left(\frac{Q^3}N+\frac{Q^2}{\sqrt N}\right).
\]
Now use $1+Q_0\ll_{q,\eps}Q^\eps$ and Lemma~\ref{lem:dualFF}.

If $\Delta_F\ne0$, then $\xi=-c_1/(2c_2)$ satisfies
$F(\xi+Y)=-\Delta_F/(4c_2)+c_2Y^2$. Thus $X-\xi$ is flat
of order two, and $F^{[2]}=c_2$ precludes any higher order.
The matching lower bound follows from Theorem~\ref{main:size}(b).
\end{proof}

\begin{remark}
When $p$ is odd and $\Delta_F=0$, the polynomial $F=c_2(X-\xi)^2$
is exceptional. Theorem~\ref{main:criterion} then gives the stronger
bound $D_F\ll_{F,q,\eps}Q^\eps(Q^3+N)$, and Theorem~\ref{main:bezout}
gives an explicit exponent. In characteristic two, $\ell(F)$ is $1$ for
$c_1\ne0$ and $2$ for $c_1=0$. In both cases
$M_F(\kappa)\ge q^{\lceil\kappa/2\rceil}$ for large $\kappa$
by Proposition~\ref{prop:frobeniusInfinity}. Corollary~\ref{cor:frobD}
gives the order of $D_F$ for $F=X^2+C$ in this characteristic.
\end{remark}

\section{Frobenius powers and the Baier--Singh bound}\label{sec:powertransfer}

\subsection{Powers of a polynomial over a fixed field}\label{sec:mixedfixed}

In Proposition~\ref{prop:mixed} we combined the numerators over
$\overline{\F}_q$. To use Theorem~\ref{main:criterion} over $\F_q$,
we now combine them with polynomials in $t$ of small degree.

\begin{proposition}\label{prop:transfer}
Let $G\in A[X]$ have degree $v\ge1$, let $u=p^e>1$ and put
$m=\lfloor N_0/u\rfloor$. Extend the notation to $m=0$ by
$D_G(Q_0,0)=\#\mathcal X_G(Q_0)$. For fixed $G,u,q$ and
$Q_0\to\infty$, uniformly in $N_0\ge1$,
\[
 D_{G^u}(Q_0,N_0)
 =Q^{o(1)}\bigl(Q^{uv+1}+N^{1-1/u}D_G(Q_0,m)\bigr).
\]
The loss in the upper bound is at most $q^{O_{G,u,q}(Q_0/\log Q_0)}$.
\end{proposition}

\begin{proof}
Write $g_n=G(n)$. Averaging over all balls and using Lemma~\ref{lem:card} for $G^u$
gives $D_{G^u}\gg Q^{uv+1}$. Raising reduced fractions $b/g_n$
from a ball at scale $m$ to their $u$-th powers puts them in one
ball at scale $N_0$, since $u(m+1)>N_0$. Lemma~\ref{lem:dualFF}
gives the second lower bound, as $N/q^m\asymp_q N^{1-1/u}$.

In a fixed ball at scale $N_0$, each $n$ with $u\deg g_n>N_0$
allows at most $|g_n|^u/N$ numerators. Summing gives
$O_{G,q,u}(Q^{uv+1}/N)$ fractions.
For each remaining $n$ with $g_n\ne0$ there is at most one numerator
$a_n$. For those that occur write
\[
 a_n=\sum_{j=0}^{u-1}t^j b_{n,j}^u,\qquad
 \deg b_{n,j}<\deg g_n .
\]
As in \eqref{eq:mixedagree}, for each $j$ the fractions $b_{n,j}/g_n$
agree through their first $m$ coefficients, since
$c_s(b_{n,j}/g_n)^u=c_{us-j}(a_n/g_n^u)$ for $1\le s\le m$.

Choose $H=vQ_0+\max_i\deg G_i$ for $G=\sum_i G_iX^i$, so
$\deg g_n\le H$. Let $d$ be the least positive integer with
$dq^d\ge2H$ and let $R$ be the product of all primes of degree less
than $d$. Then
\[
 L:=\deg R+d\le \sum_{i=1}^{d-1}q^i+d
 \ll_q H/\log H,
\]
since the primes of degree $i$ divide $t^{q^i}-t$ and
$(d-1)q^{d-1}<2H$.

For each $n$ we seek $(\lambda_j)_{j<u}\in V_L^u$ with
$b_n=\sum_j\lambda_j b_{n,j}$ prime to $g_n$. At every prime of $g_n$
some $b_{n,j}$ is a unit by coprimality of $a_n$ and $g_n$.
By the Chinese remainder theorem choose residues
$c_j$ modulo $R$ making the combination a unit at every prime common
to $R$ and $g_n$. Take $\deg c_j<\deg R$ and put
$\lambda_j=c_j+Rw_j$, with $w_j\in V_d$.
At any remaining prime $\pi\mid g_n$ the proportion of tuples
giving zero modulo $\pi$ is at most $q^{-d}$. Indeed, fixing all
but a coordinate with $b_{n,j}$ a unit determines that coordinate
modulo $\pi$, and $\deg\pi\ge d$. The excluded proportion is thus
at most $(H/d)q^{-d}\le1/2$.

Group the parameters by a choice of tuple. Within each of the at most
$q^{uL}$ groups, remove the polynomial parts of $b_n/g_n$. The resulting
fractions are reduced and agree through at least $\max(m-L,0)$
coefficients, since the multipliers have degree less than $L$.
They occupy at most $q^L$ balls at scale $m$, and different parameters
remain distinct indices of $\mathcal X_G(Q_0)$. Hence
\[
 D_{G^u}(Q_0,N_0)
 \ll_{G,q,u} Q^{uv+1}+q^{(u+1)L}\frac N{q^m}D_G(Q_0,m).
\]
Since $L\ll_{G,q}Q_0/\log Q_0$, this suffices.
\end{proof}

\begin{corollary}\label{cor:mixedfixed}
For $k=uv$ with $u=p^e>1$ and $p\nmid v$, over a fixed field,
\[
 D_{X^k}(Q_0,N_0)
 =Q^{o(1)}\bigl(Q^{k+1}+N+Q^{v+1}N^{1-1/u}\bigr),\qquad
 M_{X^k}(\kappa)=q^{(1-1/u)\kappa+o(\kappa)} .
\]
\end{corollary}

\begin{proof}
For $v>1$, Theorem~\ref{main:criterion} and Lemma~\ref{lem:card} give
$D_{X^v}(Q_0,m)=Q^{o(1)}(Q^{v+1}+q^m)$, including $m=0$ by counting.
Apply Proposition~\ref{prop:transfer} with $G=X^v$.
For $v=1$ use Corollary~\ref{cor:frobD}. The critical upper bound
follows on taking $Q_0=\kappa$ and $N_0=(k+1)\kappa$ in
\eqref{eq:countintro}. The lower bound is Corollary~\ref{cor:pr}.
\end{proof}

\subsection{The bound of Baier and Singh}\label{sec:lit}
Baier and Singh \cite[Cor.~6.5]{BS} proposed, in our notation,
\begin{equation}\label{eq:BS}
 D_{X^k}(Q_0,N_0)\ll_q(q+1)^{(k+1)Q_0}+(q+1)^{N_0}.
\end{equation}
Their length parameter is $N_0-1$, which costs at most a factor $q+1$.
As they explained in \cite{BSe,BSsq}, a small residue representative
in the proof need not vanish. For squares they disproved the stronger
intermediate estimate with base $q$ and obtained a new bound in odd
characteristic \cite[Thm.~4.1]{BSsq}.

\begin{corollary}\label{cor:bs}
Let $u$ be the largest power of $p$ dividing $k$, allowing $u=1$.
Then \eqref{eq:BS} holds if and only if
\[
 1-1/u < (k+1)\log_q(1+1/q).
\]
\end{corollary}
\begin{proof}
Write $\sigma=1-1/u$, $a=\log_q(1+1/q)$ and
$L=\max\{(k+1)Q_0,N_0\}$. For $u>1$ we have
\[
 Q^{k/u+1}N^{1-1/u}\le Q^\sigma q^L,
\]
with equality for $N=Q^{k+1}$. By Corollary~\ref{cor:mixedfixed}
for $u>1$ and Theorem~\ref{main:criterion} for $u=1$,
\[
 D_{X^k}\le Q^{\sigma+o(1)}q^L,\qquad
 D_{X^k}(Q_0,(k+1)Q_0)\gg Q^{k+1+\sigma}.
\]
For the second bound use Corollary~\ref{cor:pr} when $u>1$ and
Lemma~\ref{lem:card} otherwise. Since $(q+1)^L=q^{(1+a)L}$,
the first estimate proves \eqref{eq:BS} for $\sigma<(k+1)a$, and
the second rules it out for $\sigma>(k+1)a$. Equality would imply
$(q+1)^{u(k+1)}=q^{u(k+1)+u-1}$, contradicting coprimality.

For uniformity in $k$, the elementary count of at most one numerator
per parameter at scale $(k+1)Q_0$ gives $D_{X^k}\le2Qq^L$ at all
scales by covering. This suffices when $(1+1/q)^{k+1}\ge q$.
For fixed $q$ only finitely many smaller $k$ remain, so their implied
constants can be absorbed into one depending on $q$ alone.
\end{proof}

In particular \eqref{eq:BS} holds whenever $p\nmid k$. For squares
it holds over $\F_2$ and fails over $\F_4$ and $\F_8$.
For $1<v<q$, Proposition~\ref{prop:mixed} alone suffices if
$R=q^{1-1/u}v^{1/u}\le(1+1/q)^{k+1}$, as at $(q,k)=(16,44)$.
Indeed, at scale $(k+1)Q_0$ its bounds sum geometrically to $O_q(R^{Q_0})$.

\section{Numerical examples and open questions}\label{sec:conj}

\subsection{Numerical checks}\label{sec:numericalchecks}
For each reduced pair $(n,a)$ we computed the first $N_0$ Laurent
coefficients of $a/F(n)$ by exact finite field arithmetic. Sorting by
this vector gives the occupancy of every ball by \eqref{eq:balls}.
The following table lists the critical maxima for consecutive degrees
starting at $\kappa=1$.
\[
\begin{array}{clcl}
\toprule
 q & F & \text{exceptional} & M_F(1),M_F(2),\ldots\\
\midrule
2&X^3&\text{yes}&2,\ 3,\ 4,\ 5,\ 6,\ 9,\ 9\\
2&X(X+1)^2&\text{yes}&1,\ 2,\ 3,\ 4,\ 5,\ 9\\
2&X^2(X+1)&\text{yes}&1,\ 2,\ 3,\ 4,\ 5,\ 9\\
2&X^3+1&\text{no}&1,\ 2,\ 4,\ 4,\ 8,\ 16\\
2&X^3+X+1&\text{no}&2,\ 4,\ 6,\ 9,\ 12,\ 20\\
\midrule
3&X^2&\text{yes}&2,\ 4,\ 8,\ 8,\ 16,\ 16\\
3&X^2+1&\text{no}&2,\ 4,\ 8,\ 12,\ 24\\
3&X(X+1)^3&\text{yes}&2,\ 4,\ 9\\
3&X^4&\text{yes}&3,\ 5,\ 12\\
3&X^4+1&\text{no}&3,\ 6,\ 9\\
3&X^2(X-1)^3&\text{yes}&3,\ 5\\
3&X^3(X^2-1)&\text{no}&2,\ 4\\
\midrule
5&X^2&\text{yes}&2,\ 4,\ 8,\ 16\\
5&X^4&\text{yes}&4,\ 16\\
7&X^2&\text{yes}&2,\ 4\\
7&X^3&\text{yes}&3,\ 9\\
\bottomrule
\end{array}
\]
For $F=X^k$ and $k\mid q-1$, every entry equals the maximum of
$k^{\omega(G)}$ over monic $G$ of degree $\kappa$. For $(q,k)=(2,3)$
the corresponding root counts of Proposition~\ref{prop:rate} have maxima
$1,3,3,3,3,9,9$, strictly smaller at four degrees.
For $X^6$ over $\F_4$ and $\kappa=2$, exactly $27$ balls attained the
maximum of $12$ predicted by Proposition~\ref{prop:mixed}, among
$201\,326\,592$ pairs.

For $X^3+X+1$ over $\F_{13}$ and $\kappa=2$ the maximum among
$748\,972\,224$ pairs was $14$, attained in $312$ balls. One centre
is $6t^{-2}-t^{-8}$. The factorisation $F-11=(X-2)^2(X+4)$ gives
the thirteen parameters $n=t^2+vt+2$, $v\in\F_{13}$, and $n=t^2-4$
gives the fourteenth. This exceeds $3^2$, the bound for exceptional
cubics with integral $\xi$.

For $F=X^u+C$ the shifts $C=0,1,t,t^2+t+1,t^3+t+1$ were tested
over the following ranges.
\[
\begin{array}{c|cccccccc}
(q,u) &(2,2)&(2,4)&(3,3)&(4,2)&(2,8)&(4,4)&(5,5)&(9,3)\\
\kappa_{\max}&5&2&2&2&1&1&1&1
\end{array}
\]
Taking $1\le\kappa\le\kappa_{\max}$ with $u\kappa>\deg C$ and
$u\kappa\le N_0\le2u\kappa$ gave $69$ choices of $(q,u,C,\kappa)$
and $440$ maxima, all agreeing with Proposition~\ref{prop:frobexact}.
The degree restriction matters. Over $\F_2$ with $u=2$ and $C=t^2+t+1$,
the two parameters of degree one give denominators $t+1$ and $t$.
Their reduced fractions are at distance $2^{-2}$, so the maximum
at $N_0=2$ is one, whereas extending the formula would give two.

Separate computations checked the rational-centre counts for $48$
random centres, the idempotent description for squares, and the
congruences in Example~\ref{ex:overzero}. For six exceptional polynomials
of degrees between $2$ and $28$, including one with $\xi=1/t$, the
series identities and pole bounds in Section~\ref{sec:crowd} were
checked through index six.

\subsection{The size of the largest cluster}
For exceptional $F$, can one give an effective bound for the least
$\kappa_1$ such that $M_F(\kappa)\le q^{\eps\kappa}$ for all
$\kappa\ge\kappa_1$? In particular, is
\[
 \log M_F(\kappa)\ll_{F,q}\frac{\kappa}{\log\kappa}
\]
always true? For $k\mid q-1$ this order would be sharp. In that case
is $M_{X^k}(\kappa)$ always the maximum of $k^{\omega(G)}$ for monic
$G$ of degree $\kappa$? Theorem~\ref{main:criterion} and covering
already give $P_\kappa(\alpha)\le q^{\rho_\kappa+\kappa-N_0+o(\kappa)}$
for exceptional $F$ at $\rho_\kappa<N_0\le\rho_\kappa+\kappa$.
An effective error term here would also improve the intermediate
bounds of Section~\ref{sec:bezout} for fixed $q$ and large $\kappa$.

For nonexceptional $F$ it remains to determine the exponent of
$M_F(\kappa)$ in general. Even for $p>k$, ramification over nonzero
values gives only part of the answer.

\begin{example}\label{ex:leading}
Take $F=X^5+X+1$, $p>5$. The four roots of $F'=5X^4+1$ are simple,
and at most one is a root of $F$, since $F(\xi)=1+4\xi/5$ there.
Thus $\ell(F)=2$. Yet $d_*(F)=1$. Indeed $h=0$ gives degree one and
every other shift leaves a term of degree four. For
$b=t^{\lfloor2\kappa/5\rfloor+1}$ and monic $n=bw$ of degree $\kappa$,
\[
 \frac1{b^5}-\frac{w^5}{F(n)}=\frac{n+1}{b^5F(n)},\qquad
 \left|\frac{n+1}{b^5F(n)}\right|<q^{-6\kappa}.
\]
The fractions are reduced since $F(n)\equiv1\bmod w$. Hence
$M_F(\kappa)\ge q^{3\kappa/5-1}$, compared with the exponent
$\kappa/2$ from $\ell(F)$.
\end{example}

Contact with a low-degree polynomial can also occur at several
points \cite{Ly2}. In characteristic $13$ take
$F=(X^2-1)^5+X$. The derivative is squarefree and prime to $F$
by the Euclidean algorithm, so $\ell(F)=2$. For monic $b$ of degree
$\lfloor2\kappa/5\rfloor+1$, choose monic $n$ of degree $\kappa$
with $n^2\equiv1\bmod b$. Then $a_n=((n^2-1)/b)^5$ satisfies
$b^5a_n-F(n)=-n$. Since $(n,F(n))=1$, these fractions are reduced,
and $|a_n/F(n)-1/b^5|<q^{-11\kappa}$. The choice of signs at the
prime divisors of $b$ gives $M_F(\kappa)\ge2^{\omega(b)}q^{3\kappa/5-1}$.

Do flat polynomials and contact with polynomials of small degree
determine the exponent for $p>k$? In small characteristic, is the
exponent $\beta_p$ of Theorem~\ref{main:size}(a) optimal? Over the
integers, the analogous classification would single out polynomials
with one root \cite{BCLZ}. The use of derivatives in $t$ in
Section~\ref{sec:fixedq} leaves open how to prove that direction
over the integers.

\section*{Contributions}
The first three authors introduced the equations for squares in
their 2023 note \cite{BBC}. They proved linear independence of the
Hankel matrices. The dimension of the full intersection remained
undetermined.

The second author investigated an unconditional function field
analogue of his work under Hooley's Hypothesis $R^*$ \cite{BR},
starting from the squarefree case of Sawin and Shusterman \cite{SS}.
In working sessions with Claude (Anthropic) he developed the
B\'ezout argument for reduced fractions, first for squares and then
for powers. Claude supplied the step for nonsquarefree moduli in the
initial approach, the flat-polynomial construction, and the adaptation
of the quadratic argument from \cite{BCLZ}. The shifted monomial
construction originated in the fourth author's work with ChatGPT
on the integer problem and was adapted to function fields with Claude.

In sessions with the fourth author, ChatGPT and Codex (OpenAI)
simplified the B\'ezout argument and contributed the Frobenius
construction, the exact maxima for $X^{p^e}+C$, the mixed-power
bound and examples that refined the open questions.
The fourth author communicated the proof for powers and the
idempotent formulation in \cite{Ly}, the rational-centre counts,
ramification over zero and the general exceptional B\'ezout bound
in \cite{Ly2}, and the full criterion in \cite{Ly3}.
Claude assisted the second author in merging these arguments, expanding
the proofs and deriving the lower bound in Proposition~\ref{prop:rate}.
Claude and Codex assisted with presentation and numerical checks.
The subsequence argument and the shorter dimension estimates in
Section~\ref{sec:fixedq}, the sharpness construction in
Proposition~\ref{prop:mixed}, and the arguments of
Section~\ref{sec:powertransfer} were developed with Codex during revision.
The proofs have not been formally verified. The authors take
responsibility for the content of the paper.

\section*{Acknowledgements}
The first author was supported by SEED grant 8416 of the Thapar Institute of Engineering and Technology, Patiala. The second and third authors thank the Ramakrishna Mission Vivekananda Educational and Research Institute for excellent working conditions. The second author thanks Westlake University, Hangzhou, for its hospitality and financial support during a wonderful and productive stay. The fourth author was supported by grants 207010146582502, 207010146022301, and 207010145609901. This support also enabled the fourth author to host the second author for a research visit.

\end{document}